\ifdefined\pdfoutput\pdfoutput=1\relax\fi
\documentclass[a4paper,11pt]{amsart}

\usepackage[english]{babel} %

\usepackage{mathtools} %
\usepackage{amssymb}
\usepackage[T1]{fontenc}
\usepackage{lmodern}
\usepackage{mathrsfs} %

\usepackage{slashed} %
\usepackage[babel=true]{microtype} %
\usepackage[autostyle=true]{csquotes} %
\usepackage[dvipsnames]{xcolor} %
\usepackage{graphicx} %
\usepackage{comment} %
\usepackage{etoolbox}

\calclayout
\usepackage[
    citestyle=numeric-comp,
    bibstyle=numeric-comp,
    backend=biber,
    url=true,
    doi=true,
    isbn=false,
    giveninits=true,
    maxbibnames=100,
    maxcitenames=10,
    sorting=nyt
]{biblatex}

\DeclareDelimFormat[textcite]{multinamedelim}{\textendash}
\DeclareDelimAlias[textcite]{finalnamedelim}{multinamedelim}

\DeclareSourcemap{
  \maps{
    \map{ %
        \step[fieldset = month, null]
        \step[fieldset = day, null]
        \step[fieldset = language, null]
    }
    \map{ %
        \step[fieldsource = doi, final]
        \step[fieldset = url, null]
    }
    \map{ %
        \step[fieldsource = eprint, final]
        \step[fieldset = url, null]
    }
  }
}

\makeatletter
\IfFileExists{Geometric Human/mymacros.sty}{%
  \providecommand*\input@path{}%
  \g@addto@macro\input@path{{Geometric Human/}}%
  \addbibresource{Geometric Human/literatur.bib}%
}{%
  \addbibresource{literatur.bib}%
}
\makeatother

\definecolor{Heather}{RGB}{164, 132, 172}
\usepackage[pdfusetitle,bookmarks,pdfpagelabels,hypertexnames=false]{hyperref} %
\hypersetup{
  colorlinks,
  urlcolor=Periwinkle,
  citecolor=Heather,
  linkcolor=teal,
  breaklinks=true,
  final,
}
\usepackage[biblatex=true]{embrac} %

\usepackage{tikz}
\usetikzlibrary{cd} %
\usetikzlibrary{babel}

\usepackage[shortlabels]{enumitem}
\setlist[enumerate,1]{label=\upshape(\arabic*), ref=\arabic*}
\newlist{myenumi}{enumerate}{1}
\setlist[myenumi,1]{label=\upshape(\roman*), ref=\roman*}
\newlist{myenuma}{enumerate}{1}
\setlist[myenuma,1]{label=\upshape(\alph*), ref=\alph*}

\numberwithin{equation}{section}
\allowdisplaybreaks[1]

\usepackage[noabbrev,capitalise]{cleveref} %
\crefdefaultlabelformat{#2\textup{#1}#3}
\creflabelformat{enumi}{(#2#1#3)}

\usepackage{thmtools}
\makeatletter
\ifdefequal{\@ynthm}{\@amsthm@saved@ynthm}{%
  \patchcmd{\thmt@autorefsetup}{\ifthmt@hassibling}{\iffalse}{}{}
}{}
\makeatother

\declaretheorem[name=Theorem, numberwithin=section, refname={Theorem,Theorems}]{thm}
\declaretheorem[name=Lemma, numberlike=thm, refname={Lemma,Lemmas}]{lem}

\declaretheorem[name=Proposition, numberlike=thm, refname={Proposition,Propositions}]{prop}
\declaretheorem[name=Definition, numberlike=thm, style=definition, refname={Definition,Definitions}]{defi}
\declaretheorem[name=Example, numberlike=thm, style=remark, refname={Example,Examples}]{ex}
\declaretheorem[name=Remark, numberlike=thm, style=remark, refname={Remark,Remarks}]{rem}

\declaretheorem[name=Construction, numberlike=thm, style=remark, refname={Construction,Constructions}]{const}

\declaretheorem[name=Theorem, numbered=no]{thm*}
\declaretheorem[name=Lemma, numbered=no]{lem*}
\declaretheorem[name=Claim, numbered=no]{claim*}
\declaretheorem[name=Notation, numbered=no, style=remark]{nota*}
\declaretheorem[name=Construction, numbered=no, style=remark]{const*}
\declaretheorem[name=Open Question, numbered=no]{que*}

\declaretheorem[name=Theorem, refname={Theorem,Theorems}]{prethm}

\makeatletter
\usepackage{letltxmacro}
\newcount\llarull@aftergroup
\newrobustcmd*\aftergroup@def[1]{%
  \global\advance\llarull@aftergroup\@ne
  \expandafter\GlobalLetLtxMacro
    \csname llarull@aftergroup@\the\llarull@aftergroup\endcsname#1%
  \expandafter\llarull@restore@aftergroup
    \csname llarull@aftergroup@\the\llarull@aftergroup\endcsname#1%
}
\newcommand*\llarull@restore@aftergroup[2]{%
  \aftergroup\LetLtxMacro\aftergroup#2\aftergroup#1%
  \aftergroup\global\aftergroup\undef\aftergroup#1%
}
\disable@package@load{etextools}{}
\usepackage{autonum}
\reenable@package@load{etextools}
\makeatother

\usepackage{todonotes}

\makeatletter
\providecommand\@dotsep{5}
\def\listtodoname{List of Todos}
\def\listoftodos{\@starttoc{tdo}\listtodoname}
\makeatother
\NewDocumentCommand{\mytodolabel}{m}{\hypersetup{hidelinks}\textsf{\textbf{#1:}} }
\NewDocumentCommand{\mytodo}{mmm}{\todo[size=\tiny,fancyline,color=#3]{\mytodolabel{#2}#1}}

\newcommand{\mytodoentry}[3]{%
  \noindent{\setlength{\fboxsep}{0.7pt}\colorbox{#3}{\mytodolabel{#2}\unskip}} #1\par}
\NewDocumentCommand{\notethread}{m}{%
  \begingroup
  \let\mytodo\mytodoentry
  \todo[size=\tiny,fancyline,backgroundcolor=gray!10,linecolor=gray,nolist]{#1}%
  \endgroup}

\usepackage{mymacros}

\makeatletter
\newcommand{\raisemath}[1]{\mathpalette{\raisem@th{#1}}}
\newcommand{\raisem@th}[3]{\raisebox{#1}{$#2#3$}}
\makeatother
\makeatletter
\newcommand{\killDescendersM}[1]{\mathpalette{\killD@scendersM{#1}}}
\newcommand{\killD@scendersM}[2]{\raisebox{0pt}[\height][0pt]{$#2#1$}}
\makeatother

\DeclareRobustCommand{\minwidthbox}[2]{%
	\ifmmode%
	\expandafter\mathmakebox
	\else%
	\expandafter\makebox
	\fi
	[\ifdim#2<\width\width\else#2\fi]{#1}%
}
\makeatletter
\newcommand{\NewPairedDelimiter}[3]{%
  \expandafter\DeclarePairedDelimiter\csname PAIRED\string#1\endcsname{#2}{#3}%
  \newcommand#1{%
    \@ifstar{\csname PAIRED\string#1\endcsname*}%
            {\csname PAIRED\string#1\endcsname}%
  }%
}
\newcommand{\NewPairedDelimiterX}[4]{%
  \expandafter\DeclarePairedDelimiterX\csname PAIREDX\string#1\endcsname[2]{#2}{#3}{#4}%
  \newcommand#1{%
    \@ifstar
      {\csname PAIREDX\string#1\endcsname*}%
      {\@ifnextchar[
         {\csname PAIREDX\string#1\endcsname}%
         {\csname PAIREDX\string#1\endcsname}%
      }%
  }%
}
\makeatother

\let\norm\relax %
\NewPairedDelimiter{\norm}{\Vert}{\Vert}
\NewPairedDelimiter{\brackets}{(}{)}
\NewPairedDelimiter{\sqbrackets}{[}{]}
\NewPairedDelimiter{\angles}{\langle}{\rangle}
\NewPairedDelimiterX{\scalarproduct}{\langle}{\rangle}{#1\mkern2mu,#2} 
\NewPairedDelimiter{\floor}{\lfloor}{\rfloor}
\NewPairedDelimiter{\ceil}{\lceil}{\rceil}

\newcommand{\To}[1]{\xrightarrow{\minwidthbox{#1}{2em}}} %
\newcommand{\Mapsto}{\xmapsto{\minwidthbox{\mbox{ }}{1em}}} %

\newcommand\SetSymbol[1][]{\nonscript\:#1\vert\allowbreak\nonscript\:\mathopen{}}
\providecommand\given{} %
\DeclarePairedDelimiterX\set[1]\{\}{\renewcommand\given{\SetSymbol[\delimsize]}#1}

\NewDocumentCommand{\CP}{}{\numbers{CP}}

\RenewDocumentCommand{\interior}{m}{{\kern0pt#1}^{\mathrm{o}}}

\DeclareMathOperator{\Ad}{Ad}

\newcommand{\mathd}{\mathrm{d}\mkern-0.7mu} %

\DeclareMathOperator{\sgn}{sgn}
\DeclareMathOperator{\rank}{rank}
\DeclareMathOperator{\diag}{diag}

\DeclareMathOperator{\Lsp}{L}
\RenewDocumentCommand{\Ltwo}{}{\operatorname{\Lsp^2}}

\DeclareMathOperator{\Hkblanc}{H^k}

\NewPairedDelimiter{\Inftynorm}{\lVert}{\rVert_{\infty}}
\NewPairedDelimiter{\Anorm}{\lVert}{\rVert_{\mathcal{A}}}
\NewPairedDelimiter{\Ltwoabs}{\lvert}{\rvert_{\Ltwo}}
\NewPairedDelimiter{\Ltwonorm}{\lVert}{\rVert_{\Ltwo}}

\NewPairedDelimiter{\opnorm}{\lVert}{\rVert_{\text{op}}}
\NewPairedDelimiterX{\Ltwoscalarproduct}{\langle}{\rangle_{\Ltwo}}{#1\mkern2mu,#2} 
\NewPairedDelimiterX{\Hkscalarproduct}{\langle}{\rangle_{\Hkblanc}}{#1\mkern2mu,#2}

\DeclareMathOperator{\pr}{pr}

\DeclareMathOperator{\Aut}{Aut}

\makeatletter
\newcommand{\mylabel}[2]{#2\def\@currentlabel{#2}\label{#1}}
\makeatother

\renewcommand{\epsilon}{\varepsilon}

\renewcommand{\phi}{\varphi}

\newcommand{\full}{\mathrm{full}}

\newcommand{\slfrac}[2]{\left.#1\middle/#2\right.}

\newcommand{\Wt}{\mathrm{Wt}}
\DeclareMathOperator{\Normalizer}{N}
\DeclareMathOperator{\GroupCenter}{Z}
\DeclareMathOperator{\RepRing}{R}
\DeclareMathOperator{\LieCenter}{\mathfrak{z}}
\newcommand{\iWt}{\dot{\mathrm{W}}\mathrm{t}}

\DeclareMathOperator{\conv}{conv}

\RenewDocumentCommand{\ch}{}{\mathrm{ch}}
\NewDocumentCommand{\EulerClass}{}{e}
\newcommand{\grch}{\mathrm{ch}_{\mathrm{gr}}}
\newcommand{\cho}{\mathrm{ch}^{\mathrm{odd}}}
\newcommand\restrict[2]{#1\raisebox{-.2ex}{$|$}\raisebox{-0.6ex}{}_{#2}}
\DeclarePairedDelimiterX\pairing[2]{\langle\mkern-5mu\langle}{\rangle\mkern-5mu\rangle}{#1\mkern2mu,#2}
\RenewDocumentCommand{\width}{}{\mathscr{width}}

\title[Scalar curvature rigidity for symmetric spaces]{Scalar curvature rigidity for compact symmetric spaces}

\author{Simone Cecchini}
\address[Simone Cecchini]{Department of Mathematics, Texas A\&M University, 155 Ireland Street, College Station, TX 77843-3368, USA}
\email{\href{mailto:cecchini@tamu.edu}{cecchini@tamu.edu}}
\urladdr{\href{https://simonececchini.org}{simonececchini.org}}

\author{Samuel Lockman}
\address[Samuel Lockman]{Fakult\"at f\"ur Mathematik, Universit\"at Regensburg, 93040 Regensburg, Germany}
\email{\href{mailto:samuel.lockman@mathematik.uni-regensburg.de}{samuel.lockman@mathematik.uni-regensburg.de}}

\author{Thomas Tony}
\address[Thomas Tony]{Department of Mathematics, Texas A\&M University, 155 Ireland Street, College Station, TX 77843-3368, USA}
\email{\href{mailto:math@ttony.eu}{math@ttony.eu}}
\urladdr{\href{https://ttony.eu}{ttony.eu}}

\author{Rudolf Zeidler}
\address[Rudolf Zeidler]{Universit\"at Potsdam, Institut f\"ur Mathematik, Karl-Liebknecht-Str.\ 24--25, 14476 Potsdam, Germany}
\email{\href{mailto:rudolf.zeidler@uni-potsdam.de}{rudolf.zeidler@uni-potsdam.de}}
\urladdr{\href{https://www.rzeidler.eu}{www.rzeidler.eu}}

\thanks{This work was supported by a grant from the Simons Foundation (MPS-TSM-00007902, SC)}

\thanks{Co-funded by the Deutsche Forschungsgemeinschaft (DFG, German Research Foundation) -- Project numbers 224262486 (SFB~1085), 313840899 (SPP~2026), 560334683 (SFB~1785), 523079177, 427320536, and 390685587.}

\thanks{Co-funded by the European Union (ERC Starting Grant 101116001 -- COMSCAL).
Views and opinions expressed are however those of the author(s) only and do not necessarily reflect those of the European Union or the European Research Council.
Neither the European Union nor the granting authority can be held responsible for them.}

\hypersetup{
  pdfauthor={Simone Cecchini, Samuel Lockman, Thomas Tony, and Rudolf Zeidler},
}

\begin{document}

\begin{abstract}
We prove that compact Riemannian symmetric spaces are area-extremal for scalar curvature and, in dimensions at least three, area-rigid if their Ricci curvature is positive. 
\end{abstract}

\maketitle

\tableofcontents

\section{Introduction and main result}
\label{sec:introduction}

We say that a Riemannian metric \(g\) on a closed manifold $N$ is \emph{area-extremal} if for every Riemannian metric \(\bar g\) satisfying
\[
    \Lambda^2\bar g\geq\Lambda^2 g,
    \qquad
    \scal_{\bar g}\geq\scal_g,
\]
it follows that \(\scal_{\bar g} = \scal_g\).
Here \(\Lambda^2 (\blank)\) denotes the induced quadratic form on \(2\)-vectors.
It is called \emph{area-rigid} if these inequalities imply \(\bar g=g\).
Llarull's foundational theorem~\cite{Llarull1998} implies that the round sphere in dimensions \(\geq 3\) is area-rigid.
\textcite[34]{Gromov1996} suggested that all compact Riemannian symmetric spaces should be \emph{area-extremal}.
More generally, one can compare metrics on different manifolds by considering area non-increasing maps \(f \colon M \to N\) of non-zero degree and ask when a scalar curvature comparison inequality of the form \(\scal_M \geq \scal_N \circ f\) already implies equality, or if it implies that the map \(f\) has to be a Riemannian covering.
\textcite[Section~4, Conjecture~\(C_1\)]{Gromov2018} conjectured that all compact Riemannian symmetric spaces are area-extremal in this stronger sense and that those with positive Ricci curvature are area-rigid.
We prove this conjecture for spin maps.

\begin{prethm}\label{mainthm}
Let $(N,g_N)$ be a compact connected symmetric space, $(M,g_M)$ a closed connected Riemannian manifold, and $f\colon M\to N$ a smooth spin map of nonzero degree.
Write $n=\dim M=\dim N$.
If
\[
\Lambda^2 g_M\geq\Lambda^2 f^*g_N,
\qquad \scal_M\geq\scal_N\circ f,
\]
then $\scal_M=\scal_N\circ f$.
If, moreover, $\Ric_N>0$ and either $n\geq3$ or $f$ is $1$-Lipschitz, then $f$ is a Riemannian covering.
\end{prethm}

A smooth map \(f\colon M\to N\) is called \emph{spin} if \(w_i(T M)=f^*w_i(T N)\) for \(i=1,2\), where \(w_i\) are the Stiefel-Whitney classes.
Thus \(f\) identifies the local orientation systems of \(M\) and \(N\), so its degree is well defined up to sign.
Since the identity map is always spin, \cref{mainthm} applies to the comparison of two metrics on the same symmetric space, even when the space is nonspin.
In dimension two, the 1-Lipschitz assumption is necessary, since the round two-sphere admits area-preserving diffeomorphisms that are not isometries.

Following Llarull's rigidity theorem for the round sphere~\cite{Llarull1998}, \textcite{MinOo1998} obtained comparison results for Hermitian symmetric spaces.
\textcite{Goette2000} treated manifolds with nonnegative curvature operator and nonvanishing Euler characteristic, in particular symmetric spaces \(G/K\) with \(\rank(G)=\rank(K)\).
For their results on metric comparison in the case of rank difference one, see also~\cite[Example~2.3]{Goette2011}.

An important class of examples beyond the equal rank case consists of compact connected Lie groups \(G\) with bi-invariant metrics, presented as symmetric spaces via \(G\cong (G\times G)/\diag(G)\).
\textcite[p.~27]{GromovFourLectures} asked whether such metrics are extremal, noting that the problem is already nontrivial for \(\SO(5)\).
For semisimple \(G\), \textcite[Corollary~2]{SunDai2020} showed that a bi-invariant metric \(g\) is the only left-invariant metric \(\bar g\) satisfying \(\bar g\geq g\) and \(\scal_{\bar g}\geq\scal_g\).
In a very recent preprint, \textcite{SunSun2026} independently proved \cref{mainthm} when \(N\) is a compact connected semisimple Lie group equipped with a bi-invariant metric.

\addtocontents{toc}{\protect\setcounter{tocdepth}{1}}
\subsection*{Idea of the proof}
Following \textcite{Llarull1998}, \textcite{Goette2000} establish scalar curvature rigidity by combining the existence of a nontrivial twisted harmonic spinor with a sharp curvature estimate in the Schr\"odinger--Lichnerowicz formula.
In even dimensions, the index of their twisted Dirac operator is, up to sign, \(\deg(f)\,\chi(N)\).
For a compact symmetric space \(N=G/K\) with \(\rank(G)>\rank(K)\), however, the Euler characteristic vanishes.
We replace this single operator by a family of twisted Dirac operators whose index detects the degree of \(f\) even when \(\chi(N)=0\).

For odd-dimensional spheres, \textcite{Li2024} used the spectral flow of a path of twisted Dirac operators with unitarily equivalent endpoints.
See also \textcite{BaerZiemke2025}.
More recently, \textcite{LockmanZeidler2026} and, independently, \textcite{FrenckSchickSchoenlinner2026} used family index theory to prove scalar curvature rigidity results for products of certain manifolds including products of convex hypersurfaces.

Our starting point is an observation about the gauge transformation identifying the endpoints in the proof of \textcite{Li2024}.
For the presentation \(\Sphere^{2m-1}=\Spin(2m)/\Spin(2m-1)\), it is, up to a constant sign, the composition of the Cartan embedding $\Sphere^{2m-1} \to \Spin(2m)$, with a half-spin representation of \(\Spin(2m)\).

Consider now a connected compact symmetric space \(X=G/K\) with defining involution \(\sigma\).
Composing the Cartan embedding
\[
    c\colon X\longrightarrow G,\qquad gK\longmapsto g\,\sigma(g)^{-1},
\]
with a unitary representation \(\rho\colon G\to\U(V)\) gives a gauge transformation of the trivial bundle \(X\times V\).
Clutching by \(\rho\circ c\) yields a vector bundle over \(X\times\Sphere^1\), which may also be viewed as an \(\Sphere^1\)-parametrized family of bunds over \(X\).

The central idea is to combine these clutched bundles with locally defined vector bundles \(\mathcal W\to X\) arising from representations of a double cover \(\widehat K\) of \(K\).
Pulling back along \(f\), we obtain a family of twisted Dirac operators on \(M\) parametrized by a torus of dimension \(q=\rank(G)-\rank(K)\), with one circle for each clutching map.
For \(q=0\) we recover the classical spinor twist of \textcite{Goette2000}.

At the other extreme, when the target is a simply connected compact Lie group \(G\) of rank \(r\) with a bi-invariant metric, we have \(q=r\) and may take \(\mathcal W\) to be the trivial line bundle.
The clutching maps are, up to inversion, the fundamental representations \(\rho_i\colon G\to\U(V_i)\), \(i=1,\ldots,r\).
As a consequence of the Atiyah--Hodgkin theorem~\cite{Atiyah-K-theory-Lie-grps,Hodgkin-K-theory-Lie-grps}, the product of their odd Chern characters
\[
    \cho(\rho_1)\smile\cdots\smile\cho(\rho_r)
\]
is a nonzero multiple of the orientation class of \(G\).
Since \(\deg(f)\neq 0\), the family index of the corresponding family of Dirac operators is nonzero by an application of the Atiyah--Singer family index theorem.

The same representations yield the sharp curvature estimate.
The highest weight of the tensor product \(V_1\otimes\cdots\otimes V_r\) is the sum of the fundamental weights, hence the Weyl vector of \(G\).
This is also the highest weight of the spin representation
\[
    G\xrightarrow{\widetilde{\Ad}}\Spin(\mathfrak g)\longrightarrow\U(\Sigma_{\mathfrak g}).
\]
The two representations therefore have the same largest Casimir eigenvalue.
This yields the required lower bound for the curvature term in the Schr\"odinger--Lichnerowicz formula.

In the Lie group case, our proof and that of \textcite{SunSun2026} use the same twisting bundle.
While they apply the index theorem on the product of \(M\) with a large flat torus, we use the torus as a parameter space for a family of twisted Dirac operators on \(M\).

For general symmetric spaces, the main difficulty is to choose \(\mathcal W\) and the clutching representations so that they simultaneously yield a nonvanishing family index and the sharp curvature estimate.
For the index, we transfer the orientation class of \(G\) to \(G/K\).
With \(T_K\subset K\) a maximal torus, we pull it back along the twisted Weyl map \(G/T_K\times T_K\to G\), \((gT_K,t)\mapsto g\,t\,\sigma(g)^{-1}\), and integrate over \(T_K\) and over the fibers of \(G/T_K\to G/K\); this essentially dictates the choice of \(\mathcal W\).
For the curvature estimate, we show that the weights of the representation underlying the resulting full twisting bundle lie in the convex hull of the weights of the representation underlying the spinor bundle of \(G/K\).

\subsection*{Organization}
In \cref{sec:cartan-criterion} we formulate these requirements in terms of a \emph{Cartan datum} and prove a comparison criterion.
In \cref{sec3:construction-cartan-datum} we construct such a datum on every simply connected compact symmetric space.
In \cref{sec:proof-main-theorem} we treat flat tori and pass to finite coverings to complete the proof of \cref{mainthm}.

\subsection*{AI Statement}
Our proof for compact Lie groups grew out of a Lie-theoretic interpretation of recent family index arguments for scalar curvature rigidity. 
This proof suggested the general strategy outlined above. We used large language models to assist with representation-theoretic computations in the compact Lie group case and to identify representations satisfying both the topological and curvature conditions for general compact symmetric spaces. 
We take full responsibility for the mathematical content of the paper.

\subsection*{Formalization}
As supplementary material, we provide an AI-assisted formalization in Lean 4 of \cref{thm:existence-detecting-Cartan-datum}, based on Mathlib~\cite{mathlib2020} and the AI-authored Tau Ceti library~\cite{tauceti}.
Unlike our proof in \cref{sec3:construction-cartan-datum}, the formalization circumvents the K-theoretic Atiyah--Hodgkin theorem and also differs in other minor aspects.
For details, see the repository~\cite{lean-cartan-data}.

\addtocontents{toc}{\protect\setcounter{tocdepth}{2}}
\section{A Cartan criterion for extremality and rigidity} \label{sec:cartan-criterion}
In this section we prove a comparison criterion for targets admitting a degree- and scalar-curvature-detecting Cartan datum.
The representation-theoretic definitions are given in \cref{subsec:cartan-datum}.
\begin{thm}\label{thm:rigidity-cartan-criterion}
    Let~$X=\slfrac{G}{K}$ be a compact connected oriented symmetric space of dimension $n$ admitting a degree- and scalar-curvature-detecting Cartan datum.
    Let $M$ be a closed connected oriented Riemannian manifold of dimension $n$, and $f\colon M \to X$ a smooth spin map of non-zero degree satisfying
    \begin{equation}\label{eq:metric-comparison-assumptions}
        \Lambda^2 g_M\geq \Lambda^2 f^*g_X \quad \text{and} \quad \scal_M\geq \scal_X\circ f.
    \end{equation}
    Then $\scal_M=\scal_X \circ f$.
    If $\Ric_X>0$ and either $n\geq 3$ or~$f$ is $1$-Lipschitz, then the map~$f$ is a Riemannian covering.
\end{thm}
The proof uses the two detecting conditions in separate steps.
We construct the associated Dirac family in \cref{subsec:dirac-families}.
Degree detection gives a nonzero family index and hence a nontrivial kernel in \cref{subsec:family-index}.
Scalar-curvature detection provides the curvature estimate used to prove extremality and rigidity in \cref{subsec:proof-criterion-rigidity}.
\subsection{Cartan data and characteristic classes}\label{subsec:cartan-datum}
We first introduce the representation data and the characteristic classes needed to state the two detecting conditions. Let $X$ be a compact connected oriented Riemannian symmetric space of dimension~$n$. We fix a symmetric presentation $X=G/K$, where $G$ is a compact connected Lie group and $K \subset G$ is a closed subgroup satisfying $(G^\sigma)^0 \subseteq K \subseteq G^\sigma$, for some involutive automorphism $\sigma\colon G\to G$. This presentation can for example be obtained by letting $G$ be the identity component of the isometry group of $X$, $K$ be the isotropy subgroup at some point $x\in X$, and $\sigma$ be conjugation by the geodesic symmetry at $x$. We consider the quotient map $G\to X=\slfrac{G}{K}$ and the \textit{Cartan embedding}
\begin{equation} \label{eq:Cartan-map}
  c\colon X \To{} G,\qquad gK \Mapsto g\,\sigma\brackets{g}^{-1},
\end{equation}
where~$\sigma\colon G\to G$ is the involution defining the symmetric presentation.
Write
\[
\mathfrak g\coloneq\operatorname{Lie}(G),
\qquad
\mathfrak k\coloneq\operatorname{Lie}(K).
\]
The involution $\sigma$ determines the symmetric decomposition
\[
\mathfrak g=\mathfrak k\oplus\mathfrak p,
\qquad
\mathfrak k=\ker(\mathd \sigma_e-\id),
\qquad
\mathfrak p=\ker(\mathd \sigma_e+\id).
\]
We identify $\mathfrak p$ with $T_{eK}X$ through the differential of the quotient projection $G\to G/K$.

Throughout, we fix an $\Ad(G)$-invariant inner product $\langle\cdot,\cdot\rangle_{\mathfrak g}$ on $\mathfrak g$ for which $\mathd \sigma_e$ is orthogonal and whose restriction to $\mathfrak p$ induces the given symmetric metric $g_X$.
In particular, the decomposition $\mathfrak g=\mathfrak k\oplus\mathfrak p$ is orthogonal.
We equip $\mathfrak k$ with the restricted inner product.

For \(k\in K\), left multiplication \(L_k(gK)=kgK\) fixes \(eK\), and its differential there defines the isotropy representation \(\iota\colon K\to\SO\brackets{\mathfrak p}\).
Under the identification \(\mathfrak p\cong T_{eK}X\), this gives \(\iota(k)=(\mathd L_k)_{eK}=\Ad_G(k)|_{\mathfrak p}\).
We define $\widehat{K}$ as the pullback of $\iota$ along the double covering $\Spin\brackets{\mathfrak p}\to \SO\brackets{\mathfrak p}$:
\begin{equation}\label{eq:defintion-of-K-hat}
\begin{array}{c@{\qquad}l@{\qquad}c}
\widehat K\coloneqq K\times_{\SO\brackets{\mathfrak p}}
\Spin\brackets{\mathfrak p}
& \xrightarrow{\quad\quad} & \Spin\brackets{\mathfrak p} \\[4pt]
\Big\downarrow & & \Big\downarrow \\[4pt]
K
& \xrightarrow{\quad\iota\quad} & \SO\brackets{\mathfrak p}.
\end{array}
\end{equation}
We regard every $K$-module and every $\Spin\brackets{\mathfrak p}$-module also as a $\widehat K$-module by pullback along the double covering $\widehat{K} \to K$ and the map $\widehat{K}\to \Spin\brackets{\mathfrak p}$, respectively.
Let
\[
p \colon G\longrightarrow X=G/K,
\qquad
q \colon \widehat K\longrightarrow K
\]
denote the quotient projection \(p(g)=gK\) and the double covering \(q(k,a)=k\), respectively.
Thus \(p\) is a principal \(K\)-bundle.
Put \(z=(e_K,-1)\), a central involution of \(\widehat K\), so that \(\ker q=\{1,z\}\).

\begin{defi}[Cartan datum] \label{def:Cartan-datum}
  A \textit{Cartan datum} on~$X=\slfrac{G}{K}$ is a tuple
  \begin{equation}
    \brackets{W;\set{V_i}_{i\in \mathcal{O}}}
  \end{equation}
  where $W$ denotes a finite-dimensional $\Z/2\Z$-graded unitary $\widehat{K}$-module on which~$z$ acts as~$-1$, and each $V_i$ is a non-zero finite-dimensional unitary $G$-module, where $\mathcal{O}$ is a finite set.
  Its \textit{full coefficient module} is defined via
  \begin{equation} \label{eq:def_full-coefficient-module}
    F_{\full}\coloneqq W\otimes \bigotimes_{i \in \mathcal{O}} \restrict{V_i}{K},
  \end{equation}
  and we write $W^0$ and $W^1$ to denote the even and odd parts of $W$, respectively.
\end{defi}

\begin{ex}
  For $n$ even, let $\Sigma_{\mathfrak p}$ be the graded
  complex spin representation of $\Spin(\mathfrak p)$.
  Then, by precomposing with $\iota \colon \widehat{K} \to \Spin(\mathfrak{p})$, we get that
  \[
    \brackets{\Sigma_{\mathfrak p}; \emptyset}
  \]
  defines a Cartan datum on $X$, corresponding to the classical spinor twist used by Goette and Semmelmann~\cite{Goette2000}. In \cref{ex:equal-rank}, we will see that our general
  construction recovers this Cartan datum whenever $\rank(G)=\rank(K)$.
\end{ex}

Now, we wish to talk about the Chern character of $W$ in the definition of a Cartan datum on $G/K$.
However, since a finite-dimensional unitary \(\widehat K\)-module \(\rho_V \colon \widehat{K} \to \U(V)\) need not descend to a \(K\)-module, the associated bundle \(G\times_K V\) is not defined in general.
Nevertheless, one can still define its Chern character.
Since this will be used heavily in this paper, we provide the details for this construction.
Let $H$ be a compact Lie group, and let $P \to Y$ be an $H$-principal bundle.
Let $\R[[\mathfrak{l}]]^{H}$ denote the $\R$-algebra of formal power series on the Lie algebra $\mathfrak{l}$ of $H$, which are invariant under the adjoint action $\Ad_H \colon H \to \Aut(\mathfrak{l})$.
The Chern--Weil homomorphism associated to this principal bundle is an $\R$-algebra homomorphism
\begin{align}\label{eq:Chern-Weil-hom-P}
    \mathbb{CW}_{P\to Y} \colon \R[[\mathfrak{l}]]^{H} \to \HZ^{\mathrm{ev}}(Y, \R).
\end{align}
Let $q \colon H' \to H$ be a finite covering of $H$ and let $\rho \colon H' \to \U(V)$ be a representation of $H'$.
In this article, we will always use $q$ to identify $\mathrm{Lie}(H') \cong \mathfrak{l}$.
Consider the formal power series on $\mathfrak{l}$, given by
\begin{equation}\label{eq:Chern-Weil-for-H'-hat-rep}
    \ch_{V} \colon Z \mapsto \tr\exp\!\left(\frac{\iu}{2\pi}\rho_{*}(Z)\right), \qquad Z \in \mathfrak{l}.
\end{equation}
If $\rho$ descends to a representation of $H$, then this is the power series which gives rise to the Chern character of $G \times_K V$.
However, to apply the Chern-Weil homomorphism, we only need to check that \eqref{eq:Chern-Weil-for-H'-hat-rep} is invariant under the adjoint action of $H$.
To see this, note that for any \(h\in H\) and \(h'\in q^{-1}(h)\) we have that
\[
    \rho_{*}(\Ad_h Z)=\rho(h')\rho_{*}(Z)\rho(h')^{-1}.
\]
Hence, by conjugation invariance of the trace, we have that \eqref{eq:Chern-Weil-for-H'-hat-rep} is invariant under the adjoint action.
This means that we can apply the Chern-Weil homomorphism \eqref{eq:Chern-Weil-hom-P} to get a cohomology class
\begin{align}
    \mathbb{CW}_{P\to Y}(\ch_{V}) \in \HZ^{\mathrm{ev}}(Y;\R).
\end{align}
Observe also that the above construction is additive under direct sums and multiplicative under taking tensor products.
This means that we can now define the Chern character of an $H'$-module.

\begin{defi}\label{def:chern-character-of-covering}
    Let $\RepRing(H')$ denote the unitary representation ring of $H'$.
    The Chern character associated to the $H$-principal bundle $P \to Y$ is the ring homomorphism
    \begin{align}
        \ch^{H'} \colon \RepRing(H')&\longrightarrow \HZ^{\mathrm{ev}}(Y;\R) \\
        {[V -W]} &\mapsto \mathbb{CW}_{P\to Y}(\ch_{V}) - \mathbb{CW}_{P\to Y}(\ch_{W}).
    \end{align}
     For a $\Z/2\Z$ graded $H'$-module $V$, we define the graded Chern character of $V$ as
    \[
        \grch^{H'}(V)
        \coloneq\ch^{H'}(V^0)-\ch^{H'}(V^1),   
    \]
    where $V^0$ and $V^1$ denote the even and odd parts of $V$, respectively.
    We usually omit the superscript, as it will be clear from context.
\end{defi}
\begin{rem}
    For a one-dimensional unitary representation \(\mu\colon H'\to\U(1)\), the order \(d=\abs{\mu(\ker q)}\) divides the degree of the covering \(q\).
    For any positive multiple \(m\) of \(d\), let \(L_{\mu^m}\to Y\) be the line bundle associated to \(P\) via this descended representation.
    Since \(\mathd(\mu^m)_e=m\,\mathd\mu_e\), the Chern--Weil formula \eqref{eq:Chern-Weil-for-H'-hat-rep} gives
    \begin{equation}\label{eq:covering-character-power}
        \ch^{H'}([\mu])=\exp\!\left(\frac{1}{m}c_1(L_{\mu^m})\right).
    \end{equation}
\end{rem}
We now fix our convention for the odd Chern character.
Let $E\to B$ be a Hermitian vector bundle over a closed smooth manifold and $\gamma$ a unitary gauge transformation of $E$.
Its mapping torus is the bundle
\begin{equation}\label{eq:clutching}
    E_{\gamma} =\frac{([0,1]\times E)}{((1,v)\sim(0,\gamma(v)))}
    \longrightarrow B \times S^1.
\end{equation}
The identification of $E_\gamma$ with $E$ over $B\times\{0\}$ defines the relative class
\begin{equation}\label{eq:definition-K1-elements}
    [E,\gamma]\coloneq[E_\gamma]-[\proj_B^*E]\in\K^0(B\times S^1,B\times\{0\})\cong\K^{-1}(B).
\end{equation}
Every odd $K$-class admits such a representative after stabilization.
Orient \(S^1\) by increasing \(t\) and let \(u\in\HZ^1(S^1;\R)\) be the class satisfying \(\int_{S^1}u=1\).
We define \(\cho(E,\gamma)\in\HZ^{\mathrm{odd}}(B;\R)\) by the K\"unneth decomposition
\begin{equation}\label{eq:odd-clutching-convention}
    \ch(E_\gamma)=\proj_B^*\ch(E)
    +\proj_B^*\cho(E,\gamma)\smile\proj_{S^1}^*u.
\end{equation}
With this convention, the map \(S^1\to\U(1)\), \(z\mapsto z\), has odd Chern character \(u\).

The clutching description gives a group homomorphism
\begin{equation}\label{eq:odd-chern-group-hom}
    \cho \colon \K^{-1}(B) \to \HZ^{\mathrm{odd}}(B; \R).
\end{equation}
Note by \eqref{eq:definition-K1-elements} that addition in $\K^{-1}(B)$ corresponds to
\begin{align}\label{eq:addition-of-odd-classes}
    [E, \gamma] + [F, \beta] = [E \oplus F, \gamma \oplus \beta],
\end{align}
and if $E = F$, one gets by a homotopy of gauge transforms that $[E, \gamma] + [E, \beta] = [E, \gamma\beta]$.
We also see by \eqref{eq:definition-K1-elements} that the product $[F] \otimes [E, \gamma]$ in $\K^*(B)$ of an even class $[F]$ and an odd class $[E, \gamma]$ can be written as $[F \otimes E, 1 \otimes \gamma]$, and one readily checks that the odd Chern character satisfies
\begin{align}\label{eq:other-bundle}
    \cho([F \otimes E, 1 \otimes \gamma]) = \ch(F) \smile \cho(E, \gamma).
\end{align}
Similarly, by appealing to Bott periodicity, one finds that the Chern character $\ch{([E, \gamma] \otimes [F, \beta])}$ of the product of two odd classes $[E, \gamma]$ and $[F, \beta]$ equals $\cho([E, \gamma]) \smile \cho([F, \beta])$.
Consequently, we can package the odd Chern character together with the ordinary Chern character to obtain a $\Z/2\Z$-graded ring isomorphism
\begin{equation}
    \ch \colon \K^{*}(B) \otimes \R \to \HZ^{*}(B; \R).
\end{equation}
For clarity, we continue to write $\cho$ when applying the Chern character to purely odd classes.
\begin{rem}\label{rem:gauge-trans-not}
    The reader should be aware that we will interchangeably write gauge transformations $\gamma$ as bundle isomorphisms $\gamma \colon E \to E$ and as sections of the corresponding automorphism bundle $\gamma \colon B \to \mathrm{Aut}(E)$, without further reference.
\end{rem}

The following special case is central for the proof of the main theorem.
\begin{const}\label{const:G-modules-and-vector-bundles}
  Let $\rho_V \colon G\to\U(V)$ be a finite dimensional unitary representation and let
  \[
    \gamma_V \colon = \rho_V \circ c \colon X \to G \to \U(V)
  \]
  be the gauge transform of the trivial vector bundle $X \times V$, where $c$ is the Cartan embedding (see \eqref{eq:Cartan-map}).
  We introduce the notation $E_V \coloneq E_{\gamma_V}$ for the corresponding vector bundle constructed in \eqref{eq:clutching}.
  Note that since the gluing maps are unitary, the Hermitian metric on $V$ extends to a hermitian metric on $E_V$.
  To abbreviate formulas below, we introduce the notation
  \begin{align}\label{eq:eta-odd-chern}
      \eta_V \coloneq \cho(\gamma_V) \in \HZ^{\mathrm{odd}}(X;\R).
  \end{align}
\end{const}
For a finite-dimensional unitary $\widehat K$-module $A$, we define its metric Casimir by
\begin{equation} \label{eq:def-metric-Casimir}
  C^A\coloneq
  -\sum_{\alpha=1}^{\dim\mathfrak k}
  \rho_{A,*}(z_\alpha)^2
  \in\End(A),
\end{equation}
where $(z_\alpha)_{\alpha=1}^{\dim\mathfrak k}$ is an orthonormal basis of $\mathfrak k$ for the inner product fixed above.
The operator $C^A$ is independent of the choice of orthonormal basis and is nonnegative and self-adjoint.
If $A$ is irreducible, then the endomorphism $C^A$ acts as a scalar, which is given by \eqref{eq:highest-weight-formula}.
\medbreak
\begin{defi}[Degree- and scalar-curvature-detecting]
\label{def:degree-scalar-curvature-detecting}
Let $(W;\{V_j\}_{j \in \mathcal{O}})$ be a Cartan datum for $X=G/K$.
The datum is called
\begin{enumerate}
\item \textit{degree detecting} if there exists an $a\in\R\setminus\{0\}$ such that
\[
\grch^{\widehat K}(W)
\smile
\prod_{j \in \mathcal{O}} \eta_{V_j}
=
a[X]^*
\quad\text{in }\HZ^*(X;\R),
\]
where $[X]^*\in \HZ^n(X;\R)$ denotes the orientation class of $X$.

\item \textit{scalar curvature detecting} if its full metric Casimir satisfies
\begin{equation} \label{eq:casimir_estimate}
C^{F_{\full}}
\leq
\frac{\scal_X}{8}\,
\id_{F_{\full}}.
\end{equation}
\end{enumerate}
\end{defi}
\begin{rem}
    Note that a necessary condition for a Cartan datum on $X$ to be degree detecting is that $n + \abs{\mathcal{O}}$ is even.
\end{rem}

The above definition is well suited for taking products, as shown by the following lemma.
The proof is an elementary exercise in understanding the definitions, but we nevertheless include a proof for the convenience of the reader.
\begin{lem}\label{lem:product-Cartan-datum}
    Let $X_1=G_1/K_1$ and $X_2=G_2/K_2$ be compact, connected, oriented Riemannian symmetric spaces.
    If each $X_i$ admits a degree- and scalar-curvature-detecting Cartan datum, then so does the product $X_1\times X_2$.
\end{lem}
\begin{proof}
Let $G \coloneq G_1 \times G_2$ and $K \coloneq K_1 \times K_2$, so that $X_1 \times X_2 \cong G/K$.
Write $(W_i;\{V_{i,k}\}_{k\in \mathcal{O}_i})$ for the datum on $X_i$ and $z_i$ for the central involution of $\widehat K_i$.
We see that
\begin{align}
    \widehat{K} \cong (\widehat K_1\times\widehat K_2)/\langle(z_1,z_2)\rangle,
\end{align}
and $z = [z_1, 1] = [1, z_2]$ is the central involution of $\widehat{K}$.
The graded tensor product $W_1 \otimes W_2$ descends to a $\widehat{K}$-module $\rho \colon \widehat{K} \to \U(W_1 \otimes W_2)$, for which $z$ acts as $-1$.
\medbreak
Let $\mathcal{O} \coloneq \{1\} \times \mathcal{O}_1 \cup \{2\} \times \mathcal{O}_2$.
Using the projections $G \to G_i$, we can form the corresponding $G$-modules $\{V_j\}_{j \in \mathcal{O}}$.
By multiplicativity and naturality of the Chern character, we have that
\begin{align}
\grch^{\widehat K}(W)
\smile \prod_{j\in\mathcal O}\eta_{V_j}
&=
\left(
    \grch^{\widehat K_1}(W_1)
    \smile \prod_{k\in\mathcal O_1}\eta_{V_{1,k}}
\right)
\times
\left(
    \grch^{\widehat K_2}(W_2)
    \smile \prod_{k\in\mathcal O_2}\eta_{V_{2,k}}
\right) \\
&= a_1a_2[X_1\times X_2]^*,
\end{align}
where $a_i$ is the nonzero degree-detecting constant for $X_i$.
Hence, we see that the Cartan datum $(W_1 \otimes W_2;\{V_{j}\}_{j\in \mathcal{O}})$ is degree-detecting.
Writing $F_i$ for the full coefficient module of the $i$th datum, the full coefficient module of the product is $F_1\otimes F_2$, and so by the definition of the Casimir operator, we see that
\[
    C^{F_1\otimes F_2}
    =
    C^{F_1}\otimes\id_{F_2}
    +
    \id_{F_1}\otimes C^{F_2}
    \le
    \frac{\scal_{X_1}+\scal_{X_2}}{8}
    \,\id_{F_1\otimes F_2},
\]
and we may finish the proof.
\end{proof}

\subsection{The associated family of Dirac operators}\label{subsec:dirac-families}
Let $X=G/K$ be as above, let $M$ be a closed connected oriented Riemannian manifold of dimension $n$, and let $f \colon M\to X$ be a smooth spin map.
Fix a Cartan datum $(W;\{V_j\}_{j \in \mathcal{O}})$ on $X$ and a spin structure on $TM\oplus f^*TX$.
Write $s \coloneq \abs{\mathcal{O}}$.
In this section, we construct a family of Dirac operators associated to this Cartan datum, which will be central for the proof of the main theorem.
We begin by explaining that if $X$ is spin, the $\widehat{K}$ module $W$ gives rise to a vector bundle over $X$.

\begin{rem}[If $X$ is spin]\label{rem:K-modules-and-vector-bundles} 
    By fixing an orientation-preserving linear isometry $\R^n\cong\mathfrak p$ and regarding $\SO\brackets{TX}$ as the bundle of orientation-preserving linear isometries $\mathfrak p\to T_xX$, we see that the map
    \begin{align}
         \Phi_1 \colon G & \to \SO\brackets{TX} \\
                g & \mapsto (\mathd L_g)_{eK} 
    \end{align}
    is a morphism of principal bundles along the isotropy representation $ \iota \colon K \to \SO(\mathfrak{p})$, covering the identity.
    If $X$ is spin, we have a lift of the structure group $\Spin\brackets{TX}\to\SO\brackets{TX}$ along the double covering $\Spin(n) \to \SO(n)$ and by forming the pullback
    \begin{equation}
        \begin{tikzcd}[ampersand replacement=\&]
    	   {\widehat{P}\coloneq G \times_{\SO(TX)} \Spin(TX)} \& {\Spin(TX)} \\
    	   G \& {\SO(TX)}
    	\arrow[from=1-1, to=1-2]
    	\arrow[from=1-1, to=2-1]
    	\arrow[from=1-2, to=2-2]
    	\arrow[from=2-1, to=2-2]
        \end{tikzcd}
    \end{equation}
    we get a $\widehat{K}$-principal bundle $\widehat{P}$.
    Hence, the $\widehat{K}$-module $\rho \colon \widehat{K} \to \U(W)$ gives a vector bundle $\mathscr{W} \coloneq \widehat{P} \times_{\widehat{K}} W \to X$.
\end{rem}

We construct the twisted spinor bundle directly, without assuming that either the spinor or the coefficient bundle exists separately.
\begin{const}[The Clifford module bundle]\label{const:Dirac-bundle}
    Just as above, the map
    \begin{align}
        \SO\brackets{TM}\times_M f^*G \To{\id\times f^*\Phi_1} \SO\brackets{TM}\times_M \SO\brackets{f^*TX} \To{\diag} \SO\brackets{TM\oplus f^*TX}
    \end{align}
    is a morphism of principal bundles along the map
    \begin{align}
        \SO\brackets{n}\times K \To{\id\times \iota} \SO\brackets{n}\times \SO\brackets{n} \To{\diag} \SO(n + n),
    \end{align}
    covering the identity.
    The chosen spin structure on $TM\oplus f^*TX$ gives a lift of the structure group
    \begin{align}
        \Spin(TM \oplus f^*TX) \to \SO(TM \oplus f^*TX)
    \end{align}
    along the double covering $\Spin\brackets{n+n}\to \SO\brackets{n+n}$.
    With this, we can form the pullback
    \begin{equation}
        \begin{tikzcd}[ampersand replacement=\&]
        	P \& {\Spin(TM \oplus f^{*}TX)} \\
        	{\SO(TM) \times_M f^*G} \& {\SO(TM \oplus f^*TX)},
        	\arrow[from=1-1, to=1-2]
        	\arrow[from=1-1, to=2-1]
        	\arrow[from=1-2, to=2-2]
        	\arrow[from=2-1, to=2-2]
        \end{tikzcd}
    \end{equation}
    which sits over the corresponding pullback diagram
    \begin{equation}
        \begin{tikzcd}[ampersand replacement=\&]
        	{ H=\frac{\Spin\brackets{n}\times \widehat{K}}{\big\langle \brackets{-1,z} \big\rangle}} \& {\Spin(n+n)} \\
        	{\SO(n) \times K} \& {\SO(n+n)}
        	\arrow[from=1-1, to=1-2]
        	\arrow[from=1-1, to=2-1]
        	\arrow[from=1-2, to=2-2]
        	\arrow[from=2-1, to=2-2]
        \end{tikzcd}
    \end{equation}  
    of Lie groups.
    Consequently, we see that $P$ is an $H$-principal bundle.
    \medbreak
    Let $\Sigma_n$ be the usual complex spinor module, with its chirality grading for even $n$ and ungraded for odd $n$ (with the oriented Clifford action).
    Write $W=W^0\oplus W^1$.
    For $\epsilon=0,1$, the tensor representation on $\Sigma_n\otimes W^\epsilon$ descends to $H$.
    Thus we obtain the bundles
    \begin{equation}\label{eq:our-spinor-bundle}
        S_{W^\epsilon}\coloneq P\times_H(\Sigma_n\otimes W^\epsilon),\qquad S_W\coloneq S_{W^0}\oplus S_{W^1}.
    \end{equation}
    Clifford multiplication on the spinor factor is equivariant and hence gives a global left action of the Clifford bundle of $TM$.
    The Levi-Civita connection and the pullback of the canonical connection on $G\to X$ induce a Clifford connection on each summand.
    Locally, $S_W$ is the ordinary spinor bundle on $M$ twisted by $f^*\mathscr W$, where $\mathscr W \to X$ denotes the locally defined vector bundle obtained as in \cref{rem:K-modules-and-vector-bundles}. Only their tensor product is needed globally.
\end{const}

Enumerate $\mathcal O=\{1,\ldots,s\}$, put $E_j=E_{V_j}$ as in \cref{const:G-modules-and-vector-bundles}, and write $h_j \colon T^s\times M\to X\times S^1$ for $(t,x)\mapsto(f(x),t_j)$.
\begin{const}[The family of Dirac operators]\label{const:mapping-torus-connections}
    First, we want to define a connection along the fibers of $E_i \to S^1$.
    We begin by defining a family of connections on the trivial vector bundle $X\times {V_i}\to X$ parametrized by~$\sqbrackets{0, 1}$ as follows.
    For $t\in \sqbrackets{0,1}$ we define
  \begin{equation} \label{eq:def-connection}
    \nabla^{i}_t\coloneqq \mathd_X+t \, \gamma_{V_i}^{-1}\brackets[\big]{\mathd_X\gamma_{V_i}}, \quad t\in \sqbrackets{0,1}.
  \end{equation}
  Since $\nabla^{i}_1 = \mathd_X+ \gamma_{V_i}^{-1}\brackets[\big]{\mathd_X\gamma_{V_i}} = \gamma_{V_i}^{-1}\circ\nabla^{i}_0\circ\gamma_{V_i}$,  the family of connections defined in \eqref{eq:def-connection} descends to a connection along the fibers of~$E_i\to S^1$.
  Since $\gamma_{V_i}$ is unitary, this connection is compatible with the Hermitian metric on~$E_i$.
  \medbreak
  For $t=(t_i)$, twist the connection on $S_W$ by the tensor product of the pullback connections $f^*\nabla^i_{t_i}$.
  Since the endpoint connections are gauge equivalent, the resulting Dirac operators on
  \begin{equation}\label{eq:family-of-Dirac-ops}
      S_W\otimes \underline{\otimes_i V_i}\longrightarrow M
  \end{equation}
  glue to a continuous vertical family $\Dirac_\bullet$ for $T^s\times M\to T^s$, twisted by $\bigotimes_j h_j^*E_j \to T^s \times M$. Here the underline denotes the trivial bundle on $M$.
\end{const}

\subsection{The non-vanishing of the family index}\label{subsec:family-index}

Fix $\epsilon\in\{0,1\}$.
The operators on the $W^\epsilon$-summand form a single family $\Dirac_\bullet^\epsilon$ over $B=T^s$, with fiber $M$ of dimension $n$.
For even $n$, let $\mathrm{Ind}(\Dirac_\bullet^\epsilon)\in\K^0(B)$ be the Fredholm index bundle of its chiral part from positive to negative spinors.

For odd $n$ we define the index by suspension over the real line.
Each $\Dirac_b^\epsilon$ is self-adjoint, so for $(\lambda,b)\in\R\times B$ the operator $\Dirac_b^\epsilon+\iu\lambda$ is invertible whenever $\lambda\neq0$.
Hence the Fredholm family $(\Dirac_b^\epsilon+\iu\lambda)_{(\lambda,b)\in\R\times B}$ is invertible outside the compact set $\{0\}\times B$, and its index bundle is a compactly supported class
\begin{equation}\label{eq:odd-family-index-suspension}
  \mathrm{Ind}(\Dirac_\bullet^\epsilon)\coloneq\mathrm{Ind}\brackets[\big]{\Dirac_\bullet^\epsilon+\iu\lambda}\in\K^0_c(\R\times B)\cong\K^{-1}(B).
\end{equation}
Reading the degree modulo $2$, as for the $\Z/2\Z$-graded Chern character above, both cases give a class in $\K^{-n}(T^s)$, and we set
\begin{equation}\label{eq:fam-index}
  \mathrm{Ind}[\Dirac_\bullet]\coloneq\mathrm{Ind}(\Dirac_\bullet^0)-\mathrm{Ind}(\Dirac_\bullet^1)\in \K^{-n}(T^s).
\end{equation}
\begin{prop} \label{prop-non-trivial-family-index}
  Let $X=G/K$ be a compact connected oriented symmetric space of dimension $n$, and let $\brackets{W;\set{V_j}_{j \in \mathcal{O}}}$ be a degree-detecting Cartan datum for $X$.
  Let $M$ be a closed connected oriented Riemannian manifold of dimension $n$, and let $f\colon M\to X$ be a smooth spin map of non-zero degree.
  Then the family index of $\Dirac_{\bullet}$ is non-zero.
\end{prop}

\begin{proof}
    Write $p \colon T^s\times M\to T^s$ and $r \colon T^s\times M\to M$ for the projections, so that the vertical tangent bundle is $T^vp=r^*TM$.
    For each \(\epsilon\in\{0,1\}\), the Atiyah--Singer family index theorem~\cite{Atiyah-SingerIV}\footnote{Since we have been using the Chern--Weil description of the Chern character, it may be more appropriate to work with the corresponding local index theorem, see \textcite{Bismut1986}, and for an elaboration of the odd-dimensional case thereof, see for example \textcite[Section~4.3]{Bunke2009}.} applied to \(\Dirac_\bullet^\epsilon\) gives %
    \[
      \ch(\mathrm{Ind}(\Dirac_\bullet^\epsilon))
      =p_!\!\left(r^*\Ahat(TM)\smile(f\circ r)^*\ch^{\widehat K}(W^\epsilon)\smile\ch\Bigl(\bigotimes_{j=1}^s h_j^*E_j\Bigr)\right),
    \]
    where \(\ch^{\widehat K}(W^\epsilon)\) is defined in \cref{subsec:cartan-datum}.
    Here  $p_! \colon \HZ^k(T^s\times M;\R)\to \HZ^{k-n}(T^s;\R)$ denotes the cohomological fiber integration map.
    Subtracting the formula for \(\epsilon=1\) from that for \(\epsilon=0\) and using the multiplicativity of the Chern character, we obtain
    \begin{equation}\label{eq:chernofind}
      \ch(\mathrm{Ind}[\Dirac_\bullet])
      =p_!\!\left(r^*\bigl(\Ahat(TM)\smile f^*\grch^{\widehat K}(W)\bigr)
                  \smile\prod_{j=1}^s h_j^*\ch(E_j)\right).
    \end{equation}

    Orient $T^s$ in coordinate order and denote its circle generators by $u_j$.
    By \eqref{eq:odd-clutching-convention},
    \[
       h_j^*\ch(E_j)=\dim V_j+r^*f^*\eta_{V_j}\smile p^*u_j.
    \]
    Put
    \[
      \omega\coloneq\grch^{\widehat K}(W)\smile\prod_{j=1}^s\eta_{V_j}\in \HZ^*(X;\R).
    \]
    After expanding the product in \eqref{eq:chernofind} over $j$, we note that only the term, which contains the product of all the classes $p^*u_j$ will contribute to the pairing with $[T^s]$. Since each $\eta_{V_j}$ is odd, reordering the factors shows that this term equals
    \[
      (-1)^{s(s+1)/2}\,p^*\brackets{u_1\smile\cdots\smile u_s}\smile r^*\brackets[\big]{\Ahat(TM)\smile f^*\omega}.
    \]
    By the projection formula $p_!(p^*\alpha\smile r^*\beta)=\alpha\int_M\beta$ and since $\langle u_1\smile\cdots\smile u_s,[T^s]\rangle=1$, we obtain
    \begin{align}
      \big\langle\ch(\mathrm{Ind}[\Dirac_\bullet]),[T^s]\big\rangle
        &=\delta(-1)^{s(s+1)/2}\int_M\Ahat(TM)\smile f^*\omega\\
        &=\delta(-1)^{s(s+1)/2}\,a\,\deg(f)\ne0.
    \end{align}
    For the last equality, recall that $\omega=a[X]^*$ with $a\ne0$ by degree detection.
    Thus $\omega$ already has degree $n=\dim M$, and only the leading term $1$ of $\Ahat(TM)$ contributes to the integral.
    This proves non-vanishing.
\end{proof}
If every $\Dirac_t$ were invertible, both summand families $\Dirac_{\bullet}^{0}, \Dirac_{\bullet}^1$ would have zero index.
Hence some $\Dirac_t$ has a nontrivial kernel.

\subsection{The curvature estimate and the comparison criterion}\label{subsec:proof-criterion-rigidity}
In this section, we use the Schrödinger--Lichnerowicz formula to derive a lower bound for $\Dirac_t^2$, where $\Dirac_{\bullet}$ is the family of Dirac operators introduced in \cref{const:mapping-torus-connections} for a scalar curvature detecting Cartan datum (\cref{prop:curvature-term-Lichnerowicz-formula}). We then relate this lower bound to the geometric assumptions of \cref{thm:rigidity-cartan-criterion} (\cref{lem:scalar-curvature-contraction}). This allows us to conclude this section with a proof of \cref{thm:rigidity-cartan-criterion}.

\medbreak
Throughout this section, we fix a compact symmetric space $X=\slfrac{G}{K}$ of dimension $n$ as in \cref{subsec:cartan-datum}.
\begin{prop}\label{prop:curvature-term-Lichnerowicz-formula}
  Let $M$ be a Riemannian manifold of dimension $n$, and let $f\colon M\to X$ be a smooth spin map.
  Suppose there exists a scalar curvature detecting Cartan datum $(W, \{V_j\}_{j \in \mathcal{O}})$ on the symmetric space $X=\slfrac{G}{K}$.
  Then the induced twisted Dirac operator~$\Dirac_{t}$ in \cref{const:mapping-torus-connections} satisfies
  \begin{equation}
    \Dirac_t^2
    \geq \nabla_t^* \nabla_t+\frac{\scal_M}{4}-\frac{\scal_X\circ f+\kappa_{\mathd f}}{8}
  \end{equation}
  for every $t \in \sqbrackets{0,1}^s$.
  Here the scalar curvature contraction~$\kappa_{\mathd f}$ is defined via
  \begin{equation} \label{eq:def_scalar_contraction}
    \kappa_{\mathd f}\coloneqq -2 \sum_{i<j} g_X\brackets[\big]{\mathcal{R}^{TX}_{\mathd f\brackets{e_i},\mathd f\brackets{e_j}}\mathd f\brackets{e_i},\mathd f\brackets{e_j}}
  \end{equation}
  for a local orthonormal frame $e_1,\dots,e_n$ of the tangent bundle of~$M$.
\end{prop}
We remind the reader of some standard facts about the connections and curvature of symmetric spaces.
The Maurer-Cartan form $\theta \in \Omega_1(G; \mathfrak{g})$ induces a connection one-form $\omega \coloneq \proj_{\mathfrak k}\theta$ on the $K$-principal bundle $G \to G/K$, and the curvature $\Omega$ of $\omega$ can be computed as
\begin{equation}\label{eq:formula-Omega}
    \Omega_g(u,v)=-[\proj_{\mathfrak p}\theta_g(u),
    \proj_{\mathfrak p}\theta_g(v)].
\end{equation}
The induced connection on $TX = G \times_K \mathfrak{p}$ is the Levi-Civita connection, and with the convention $\mathcal R_{Y, Z} = [\nabla_Y,\nabla_Z]-\nabla_{[Y,Z]}$, its curvature at $eK$ satisfies
\begin{equation}\label{eq:symmetric-space-curvature-bracket}
    \mathcal R^{TX}_{Y,Z}V=-[[Y,Z],V],
    \qquad
    \langle\mathcal R^{TX}_{Y,Z}Z,Y\rangle=\norm{[Y,Z]}^2
    \qquad(Y,Z,V\in\mathfrak p).
\end{equation}\medbreak
Now, fix a Cartan datum $(W; \{V_j\}_{j \in \mathcal{O}})$ on $X=G/K$ and let $\rho_j \colon G \to \U(V_j)$ be the representations given by the $G$-modules $V_j$. Let $\mathscr{W} \to X$ be the locally defined hermitian vector bundle from \cref{const:Dirac-bundle}. 
Since the obstruction for the $\widehat{K}$-module $W$ to descend to a $K$-module is just that of a sign, we have that the induced conjugation representation of $\widehat{K}$ on $\End(W)$ descends to $K$, and so $\End(\mathscr{W}) = G \times_K \End(W) \to X$ is well defined. Consequently, even though $\mathscr{W} \to X$ is only locally defined, its curvature $\mathcal{R}^{\mathscr{W}} \in \Omega^2(X; \End{(\mathscr{W})})$ induced from the principal $K$ connection $\omega$ is well defined.\medbreak
For each $t\in[0,1]^s$, we write $\mathbf{R}^t \in \Omega^2(X; \End(\mathscr{W}\otimes\bigotimes_{i\in\mathcal{O}}\underline{V_i})) $ to denote the curvature on the locally defined vector bundle $\mathscr{W}\otimes\bigotimes_{i\in\mathcal{O}}\underline{V_i} \to X$.
In the next lemma we give a local formula for the curvature $\mathbf{R}^t$.
\begin{lem} \label{lem:explicit-formula-curature-twisting-bundle}
    Let $h\colon U\to G$ be a local section of $G\to X$. There exists a local trivialization of the bundle $\mathscr{W}\otimes\bigotimes_{i\in\mathcal{O}}\underline{V_i}$ over $U$ in which, for every $t=(t_i)_{i\in\mathcal{O}}\in\sqbrackets{0,1}^s$, the curvature~$\mathbf{R}_t$ is given by
    \begin{align}\label{eq:local-total-curvature}
        \mathbf{R}^{t}\vert_U
        =
        \rho_{W,*}(h^*\Omega)
        +\sum_{i\in \mathcal{O}} 4t_i(1-t_i) \rho_{i,*}(h^*\Omega).
    \end{align}
    Here, each endomorphism acts on its respective tensor factor, with identity operators on the other factors.
\end{lem}
\begin{proof}
    Fix a local section $h \colon U\to G$.
    Since the connection on $\mathscr{W}$ is induced by the canonical connection on $G\to X$, its curvature in the local trivialization determined by $h$ is given by
    \begin{equation} \label{eq:curvatureW}
        \mathcal{R}^{\mathscr{W}}\vert_U=\rho_{W,*}\brackets{h^*\Omega}.
    \end{equation} \medbreak
    Fix some $t=(t_i)_{i\in \mathcal{O}}\in \sqbrackets{0,1}^s$ and an index $i\in \mathcal O$. It remains to show that the curvature of $U\times V_i \to U$ is given by 
    \begin{equation}
        4t_i(1-t_i) \rho_{i,*}(h^*\Omega)
    \end{equation}
    in the local trivialization induced by the local gauge transformation $\varphi_{i,h}\coloneqq\rho_i\circ\sigma\circ h$.\medbreak
    Let $\alpha_i \coloneq\gamma_{V_i}^{-1}\brackets[\big]{\mathd_X\gamma_{V_i}}$, so that the family of connections $\{\nabla^i_{t_i}\}_{{t_i} \in \sqbrackets{0,1}}$ on the trivial bundle $X \times V_i \to X$ from \cref{const:mapping-torus-connections} can be written as
    \begin{align}
        \nabla_{t_i}^i = \mathd_X + {t_i} \alpha_i.
    \end{align}
    By the Maurer--Cartan equation, the curvature $\mathcal{R}^{\nabla_{t_i}^i}$ of the connection $ \nabla_{t_i}^i$ is given by
    \begin{align}\label{eq:canonical-curvature}
        \mathcal{R}^{\nabla_{t_i}^i}
        =t_i\,\mathd_X\alpha_i+\brackets{t_i}^2\alpha_i\wedge\alpha_i
        =t_i(t_i-1)\alpha_i\wedge\alpha_i.
    \end{align}
    Since $\gamma_{V_i}\vert_U = (\rho_i \circ h)\varphi_{i,h}^{-1}$, we obtain that
    \begin{align}
        \varphi_{i,h}^{-1}\alpha_i\varphi_{i,h}
        &= \varphi_{i,h}^{-1}\gamma_{V_i}^{-1}
        (\mathd_X\gamma_{V_i})\varphi_{i,h}\\
        &= (\rho_i\circ h)^{-1}
        \mathd_X\big((\rho_i\circ h)\varphi_{i,h}^{-1}\big)
        \varphi_{i,h}\\
        &= (\rho_i\circ h)^{-1}\mathd_X(\rho_i\circ h)
        + \mathd_X(\varphi_{i,h}^{-1})\varphi_{i,h}\\
        &= (\rho_i\circ h)^{-1}\mathd_X(\rho_i\circ h)
        -\varphi_{i,h}^{-1}\mathd_X\varphi_{i,h}\\
        &= \rho_{i,*}(h^*\theta)
        -\rho_{i,*}((\sigma\circ h)^*\theta)\\
        &= \rho_{i,*}\big(h^*\theta-\mathd \sigma_e\circ h^*\theta\big)\\
        &= 2\rho_{i,*}\big(\proj_{\mathfrak p}h^*\theta\big).
    \end{align}
    Consequently, using \eqref{eq:canonical-curvature}, we compute that
    \begin{align}
        \varphi_{i,h}^{-1}\mathcal{R}^{\nabla_{t_i}^i}\varphi_{i,h}
        &=t_i(t_i-1)(\varphi_{i,h}^{-1}\alpha_i\varphi_{i,h})
          \wedge(\varphi_{i,h}^{-1}\alpha_i\varphi_{i,h})\\
        &=4t_i(t_i-1)\, \rho_{i,*}(\proj_{\mathfrak p}h^*\theta) \wedge\rho_{i,*}(\proj_{\mathfrak p}h^*\theta)\\
        &=4t_i(1-t_i)\rho_{i,*}(h^*\Omega),
    \end{align}
    and the lemma is proved.
\end{proof}

\begin{proof}[Proof of \cref{prop:curvature-term-Lichnerowicz-formula}]
  Let $(W, \{V_j\}_{j \in \mathcal{O}})$ be a scalar curvature detecting Cartan datum  on the symmetric space $X=\slfrac{G}{K}$. Fix a parameter $t=\brackets{t_\ell}_{\ell \in \mathcal O} \in \sqbrackets{0,1}^s$.
  By \cref{const:Dirac-bundle}, the Dirac operator~$\Dirac_t$ defined in \cref{const:mapping-torus-connections} is locally given by the spin Dirac operator of~$M$ twisted by the locally defined vector bundle
  \begin{equation}
    f^*\mathscr{W}\otimes\bigotimes_{i\in\mathcal{O}}\underline{V_i} \To{} M.
  \end{equation}
  Here~$\mathscr{W}$ is the locally defined vector bundle induced by the $\widehat{K}$-module~$W$, from \cref{const:Dirac-bundle}, which is locally equipped with the connection induced from the principal $K$ connection $\omega$.
  The bundle~$\underline{\otimes_i V_i} \to M$ is equipped with the Hermitian metric and compatible family of connections $\{f^*\nabla_{t}\}_{t \in \sqbrackets{0,1}^s}$ from \cref{const:mapping-torus-connections}. By the Schrödinger--Lichnerowicz formula \cite[Theorem~8.17]{Lawson1989} we obtain that
  \begin{equation} \label{eq:proof-Lichnerowicz-formula}
    \begin{split}
      \Dirac_t^2
      &=\nabla_t^* \nabla_t+\tfrac{\scal_M}{4}
      +\sum_{i<j}c\brackets{e_i}c\brackets{e_j}\otimes f^*\mathbf{R}^t_{e_i,e_j} \\
      &\overset{(1)}{=}\nabla_t^* \nabla_t+\tfrac{\scal_M}{4}
      -2 \sum_\alpha \underbrace{\sum_{i<j} \tfrac{1}{2} \scalarproduct[\big]{\sqbrackets{u_i,u_j}}{z_\alpha}c\brackets{e_i}c\brackets{e_j}}_{\eqqcolon A_\alpha}\otimes B_t\brackets{z_\alpha} \\
      &=\nabla_t^* \nabla_t+\tfrac{\scal_M}{4}
      +\underbrace{\sum_\alpha A_\alpha^2}_{\overset{(2)}{=}-\frac{\kappa_{\mathd f}}{8}}\otimes 1
      +1\otimes \underbrace{\sum_\alpha B_t\brackets{z_\alpha}^2}_{\overset{(3)}{\geq} -\frac{\brackets{\scal_X\circ f}}{8}}\\
      &\quad +\sum_\alpha\underbrace{-\brackets[\big]{A_\alpha\otimes 1+1\otimes B_t\brackets{z_\alpha}}^2}_{\geq 0}\\
      &\geq \nabla_t^* \nabla_t+\frac{\scal_M}{4}-\frac{\kappa_{\mathd f}+\scal_X\circ f}{8}.
    \end{split}
  \end{equation}
  Here we have fixed a local smooth section $h\colon U\to G$ and we consider the calculations in the corresponding local trivializations as in \cref{lem:explicit-formula-curature-twisting-bundle}.
  Moreover, $\set{e_i}$ denotes a local orthonormal frame of~$TM$, and $\set{z_\alpha}$ denotes an orthonormal basis of $\operatorname{span} \sqbrackets{\mathfrak p,\mathfrak p}\subseteq \mathfrak k$. We set
  \begin{equation} \label{eq:def_uell_Bs}
      u_\ell\coloneqq \brackets{\mathd L^X_{g^{-1}}}_{f\brackets{p}}\, \mathd f_p\brackets{e_\ell},
      \quad \text{and} \quad
      B_t\brackets{z}\coloneqq \rho_{W,*}\brackets{z}+\sum_{\ell=1}^s b_\ell \rho_{\ell,*}\brackets{z},
  \end{equation}
  where $b_\ell=b_{t_\ell} = 4t_{\ell}(1-t_{\ell})\in[0,1]$ and $z\in \mathfrak k$, $p\in f^{-1}\brackets{U}\subseteq M$, $g\coloneqq \brackets{h\circ f}\brackets{p}\in G$.
  It remains to show (1)-(3) in \eqref{eq:proof-Lichnerowicz-formula}.
  In the following proofs, we fix $p\in f^{-1}\brackets{U}\subseteq M$ and suppress evaluation at~$p$.
  \medbreak \textbf{Claim~(1):} $f^*\mathbf{R}^{t}_{e_i,e_j}=-B_t\brackets{\sqbrackets{u_i,u_j}}$.
  \medbreak
  \noindent
  We calculate for $x\coloneqq f\brackets{p}$ and $\overline{e}_i\coloneqq \mathd f_p\brackets{e_i} \in T_xX$
  \begin{equation} \label{eq:h*Omega}
    \begin{split}
      \brackets{h^*\Omega}_x\brackets{\overline{e}_i,\overline{e}_j}
      &= \Omega_g\brackets[\big]{\mathd h_{x} \,\brackets{\overline{e}_i},\mathd h_{x} \,\brackets{\overline{e}_j}}\\
      &= -\sqbrackets[\big]{\brackets{\pr_{\mathfrak p}\circ \, \theta_g\circ \mathd h_{x}} \,\brackets{\overline{e}_i}, \brackets{\pr_{\mathfrak p}\circ \, \theta_g \circ \mathd h_{x} }\,\brackets{\overline{e}_j}} \\
      &= -\sqbrackets{u_i,u_j}.
    \end{split}
  \end{equation}
  Here we used in the second step \eqref{eq:formula-Omega} and in the last step $\pr_{\mathfrak p}\circ \, \theta_g\circ\mathd h_{x}=\mathd L^X_{g^{-1}}$.
  The asserted formula now follows from \cref{lem:explicit-formula-curature-twisting-bundle}.
  \medbreak \textbf{Claim~(2):} $\sum_\alpha A_\alpha^2=-\slfrac{\kappa_{\mathd f}}{8}$.\medbreak
  \noindent
  We calculate
  \begin{equation}
    \begin{split}
      \sum_\alpha A_\alpha^2
      &=\sum_\alpha \brackets[\Big]{\sum_{i<j} \tfrac{1}{2} \scalarproduct{\sqbrackets{u_i,u_j}}{z_\alpha}c\brackets{e_i}c\brackets{e_j}}^2 \\
      &=\tfrac{1}{4} \sum_{i<j} \sum_{k<\ell} \scalarproduct[\big]{\sqbrackets{u_i,u_j}}{\sqbrackets{u_k,u_\ell}}c\brackets{e_i}c\brackets{e_j}c\brackets{e_k}c\brackets{e_\ell}
      =-\tfrac{1}{4} \sum_{i<j} \norm{\sqbrackets{u_i,u_j}}^2
      =-\frac{\kappa_{\mathd f}}{8}.
    \end{split}
  \end{equation}
  Here we used in the first step the definition of~$A_\alpha$ in \eqref{eq:proof-Lichnerowicz-formula}, and in the second step that $\set{z_\alpha}$ is an orthonormal basis of~$\operatorname{span}\sqbrackets{\mathfrak p,\mathfrak p}$.
  In the third step, terms with three distinct indices cancel by the Clifford relations and symmetry of the inner product, terms with four distinct indices cancel by the first Bianchi identity, and the remaining terms satisfy $c\brackets{e_i}c\brackets{e_j}c\brackets{e_i}c\brackets{e_j}=-1$ \cite[cf.][Chapter~II, proof of Theorem~8.8]{Lawson1989}.
  The last step holds by the definition of~$u_i$ in \eqref{eq:def_uell_Bs}, the fact that $\mathd L^X_{g^{-1}}$ is an isometry, and the definition of the scalar curvature contraction in \eqref{eq:def_scalar_contraction} together with \eqref{eq:symmetric-space-curvature-bracket}, which gives the symmetric-space curvature identity
  \begin{equation}
    \scalarproduct{\mathcal{R}^{TX}_{a,b}b}{a}=\norm{\sqbrackets{a,b}}^2
  \end{equation}
  for $a,b\in\mathfrak p$.
  \medbreak \textbf{Claim~(3):} $\sum_\alpha B_t\brackets{z_\alpha}^2\geq -\slfrac{\brackets{\scal_X\circ f}}{8}$.
  \medbreak
  \noindent
  By induction over~$k\in \set{0,\dots,s}$, we prove that
  \begin{equation} \label{eq:inductionb_l}
    \sum_\alpha\brackets[\Big]{\rho_{W,*}\brackets{z_\alpha}+\sum_{\ell=1}^k t_\ell\, \rho_{\ell,*}\brackets{z_\alpha}+\sum_{\ell=k+1}^s \rho_{\ell,*}\brackets{z_\alpha}}^2\geq -\frac{\scal_X\circ f}{8}
  \end{equation}
  for all $t_1,\dots,t_k\in \sqbrackets{0,1}$.
  In particular, for $k = s$ and $t_\ell=b_\ell\in \sqbrackets{0,1}$, this proves the claim.\par Since the Cartan datum $({W;\set{V_i}_{i\in \mathcal{O}}})$ is scalar curvature detecting, \eqref{eq:inductionb_l} holds for $k=0$.
  Here we  extend $\set{z_\alpha}$ to an orthonormal basis of $\mathfrak k$ and obtain the desired lower bound from the Casimir estimate in \eqref{eq:casimir_estimate} by dropping the additional non-positive squares.
  This proves the base case.
  \par Let $k\in \set{1,\dots,s}$ and suppose \eqref{eq:inductionb_l} holds for $k-1$.
  We fix $t_1,\dots,t_{k-1}\in \sqbrackets{0,1}$ and define
  \begin{equation}
    Q\brackets{y}\coloneqq \sum_\alpha\brackets[\Big]{\underbrace{\rho_{W,*}\brackets{z_\alpha}+\sum_{\ell=1}^{k-1} t_\ell\, \rho_{\ell,*}\brackets{z_\alpha}+\sum_{\ell=k+1}^s \rho_{\ell,*}\brackets{z_\alpha}}_{\eqqcolon \, C_\alpha}+y\,\rho_{k,*}\brackets{z_\alpha}}^2
  \end{equation}
  for $y\in \sqbrackets{0,1}$.
  The induction hypothesis gives $Q\brackets{1}\geq -\slfrac{\brackets{\scal_X\circ f}}{8}$.
  We take the partial trace over~$V_k$ of the estimate $Q\brackets{1}\geq -\slfrac{\brackets{\scal_X\circ f}}{8}$ and obtain
  \begin{equation}
    \begin{split}
      -\frac{\scal_X\circ f}{8} \dim\brackets{V_k}
      \leq \tr_{V_k}\brackets{Q\brackets{1}}
      &=\sum_\alpha \brackets[\big]{C_\alpha^2 \dim\brackets{V_k}+2\tr\brackets[\big]{\rho_{k,*}\brackets{z_\alpha}}C_\alpha +\tr_{V_k}\brackets[\big]{\rho_{k,*}\brackets{z_\alpha}^2}} \\
      &\leq  Q\brackets{0} \dim\brackets{V_k}.
    \end{split}
  \end{equation}
  Here we used that $\rho_{k,*}(z_\alpha)$ is traceless because $z_\alpha\in\operatorname{span}[\mathfrak p,\mathfrak p]$ and traces of commutators vanish, while the trace of its square is non-positive because it is skew-Hermitian.
  We interpolate for $y\in \sqbrackets{0,1}$ and obtain
  \begin{equation}
    Q\brackets{y}
    =\brackets{1-y}Q\brackets{0}+yQ\brackets{1}-y\brackets{1-y}\sum_\alpha \underbrace{\rho_{k,*}\brackets{z_\alpha}^2}_{\leq 0}
    \geq -\frac{\scal_X\circ f}{8}.
  \end{equation}
  This proves \eqref{eq:inductionb_l} for all $t_1,\dots,t_k\in \sqbrackets{0,1}$ and completes the induction step, which completes the proof.
\end{proof}
\begin{lem}\label{lem:scalar-curvature-contraction}
  Let $f\colon M\to N$ be a smooth area non-increasing map between two $n$-dimensional Riemannian manifolds $M$ and~$N$.
  Suppose~$N$ has non-negative sectional curvature.
  Then the scalar curvature contraction~$\kappa_{\mathd f}$ defined in \cref{prop:curvature-term-Lichnerowicz-formula} satisfies
  \begin{equation}
    0\leq \kappa_{\mathd f}\leq \scal_N\circ f.
  \end{equation}
  Moreover, if $\kappa_{\mathd f}= \scal_N\circ f$ and either $\scal_N>2\Ric_N>0$, or $\Ric_N>0$ and~$f$ is $1$-Lipschitz, then~$f$ is a local isometry.
\end{lem}
\begin{proof}
  Fix some point $p\in M$, and orthonormal bases $\set{e_i}$ of~$T_pM$ and $\set{\overline{e}_i}$ of~$T_{f\brackets{p}}N$ such that for some constants~$\lambda_i\geq 0$
  \begin{equation}
    \mathd f_p\brackets{e_i}=\lambda_i \overline{e}_i
  \end{equation}
  for all~$i$.
  Since the map~$f$ is area non-increasing, we have $\lambda_i\lambda_j\leq 1$ for all~$i\neq j$, and we obtain together with $\sec_N\geq 0$
  \begin{equation} \label{eq:estimate_scalarcurvature_contraction}
    0\leq 2\sum_{i<j} \lambda_i^2 \lambda_j^2 \sec_N\brackets{\overline{e}_i,\overline{e}_j}=\kappa_{\mathd f}\brackets{p}\leq 2\sum_{i<j} \sec_N\brackets{\overline{e}_i,\overline{e_j}}=\brackets{\scal_N\circ f}\brackets{p}.
  \end{equation}
  For the rigidity assertion, assume the stated equality and additional hypotheses.
  Since $\Ric_N>0$, there exists for every fixed~$i$ some $j\neq i$ with $\sec_N\brackets{\overline{e}_i,\overline{e}_j}>0$.
  If~$f$ is $1$-Lipschitz, equality in the upper bound in \eqref{eq:estimate_scalarcurvature_contraction} implies $\lambda_i\lambda_j=1$, hence $\lambda_i=1$.
  If~$f$ is only area non-increasing but the Riemannian manifold~$N$ satisfies additionally $\scal_N>2\Ric_N>0$, then the argument in \cite[Section~1.c]{Goette2000} yields again $\lambda_i=1$ for all $i$, and the lemma is proved.
\end{proof}
\begin{rem} \label{rem:symmetric-space-scal-ric-estimate}
  Let~$X$ be a compact symmetric space with $\Ric_X>0$ and $\dim X\geq 3$.
  Then
  \begin{equation}
    \scal_X >2\Ric_X>0.
  \end{equation}
  Indeed, the irreducible factors in the local de~Rham decomposition of~$X$ are Einstein and, since $\Ric_X>0$, have dimension at least two.
  Consequently, every eigenvalue of the Ricci endomorphism is positive and has multiplicity at least two.
  Since $\dim X\geq 3$, their sum is strictly greater than twice the largest eigenvalue, which proves the assertion \cite[cf.][Remark~1.14]{Goette2000}.
\end{rem}
\begin{proof}[Proof of \cref{thm:rigidity-cartan-criterion}]
  Let~$X=\slfrac{G}{K}$ be a compact connected symmetric space together with a degree and scalar curvature detecting Cartan datum, and $f\colon M\to X$ a smooth map of non-zero degree as in \cref{thm:rigidity-cartan-criterion}.
  Let $\Dirac_{\bullet}$ be the family of Dirac operators as in \cref{const:mapping-torus-connections}.\par By \cref{prop-non-trivial-family-index} the index $\mathrm{Ind}[\Dirac_{\bullet}]$ is nontrivial. Hence there exists a $t\in \sqbrackets{0,1}^s$ such that $\ker\brackets{\Dirac_{t}}\neq 0$.
  Fix such a $t \in \sqbrackets{0,1}^s$ and a non-trivial $u\in \ker\brackets{\Dirac_{t}}\neq 0$, and note that by \cref{prop:curvature-term-Lichnerowicz-formula}, we get that
  \begin{equation} \label{eq:Lichnerowicz-in-the-proof}
    0=\Ltwonorm{\Dirac_{t}u}^2
    \geq\underbrace{\Ltwonorm{\nabla_tu}^2}_{\geq 0}+\underbrace{\Ltwoscalarproduct[\big]{\tfrac{\scal_M-\scal_X\circ f}{4}u}{u}}_{\geq 0}
    +\underbrace{\Ltwoscalarproduct[\big]{\tfrac{\scal_X\circ f- \kappa_{\mathd f}}{8}u}{u}}_{\geq 0}.
  \end{equation}
  Here we used $\scal_M\geq \scal_X\circ f$ and $\scal_X\circ f\geq \kappa_{\mathd f}$, which hold by assumption and \eqref{eq:estimate_scalarcurvature_contraction} in \cref{lem:scalar-curvature-contraction}.
  The non-negative sectional curvature of $X$ follows from \labelcref{eq:symmetric-space-curvature-bracket}.
  It follows that the section~$u$ is parallel, so $u\brackets{p}\neq 0$ for all $p\in M$.
  Now \eqref{eq:Lichnerowicz-in-the-proof} yields the extremality statement $\scal_M=\scal_X\circ f$.
  \par If $\Ric_X>0$ and either $n\geq 3$ or~$f$ is $1$-Lipschitz, the rigidity statement follows from \eqref{eq:Lichnerowicz-in-the-proof} together with \cref{lem:scalar-curvature-contraction} and \cref{rem:symmetric-space-scal-ric-estimate}.
  Thus $f$ is a local isometry and hence a Riemannian covering.
\end{proof}

\section{Detecting Cartan data on any simply connected symmetric space} \label{sec3:construction-cartan-datum}
The Cartan Criterion in \cref{thm:rigidity-cartan-criterion} states the extremality and rigidity theorem for comparison maps into compact orientable symmetric spaces~$X=\slfrac{G}{K}$ admitting a degree- and scalar-curvature-detecting Cartan datum.
The main goal of this section is to show that simply connected symmetric spaces admit such a Cartan datum (\cref{thm:existence-detecting-Cartan-datum}).
In \cref{sec:proof-main-theorem} we show that \cref{mainthm} follows by passing to a finite Riemannian covering.
\begin{thm} \label{thm:existence-detecting-Cartan-datum}
  Let $X$ be a compact simply-connected Riemannian symmetric space.
  Then there exists a symmetric presentation $X=G/K$ admitting a degree- and scalar-curvature-detecting Cartan datum.
\end{thm}
\subsection{Some representation theory background} \label{subsec:representation-theory-backgroud}
The goal of this subsection is to introduce enough notation and standard facts about representation theory for the reader to understand the proofs in the following sections.
For further details, we refer the reader to any standard text on Lie groups and representation theory such as \cite{Knapp2002, BroeckerTomDiek}.
\medbreak Let $L$ be a compact and connected Lie group, and fix an $\Ad_L$-invariant inner product $\scalarproduct{-}{-}_{\mathfrak{l}}$ on $\mathfrak{l}$, where \(\mathfrak{l}\) denotes the Lie algebra of \(L\).
Let $T_L \subset L$ denote a maximal torus of $L$.
Write $\Lambda_L : = \Hom(T_L, S^1)$ to denote the character lattice, and write $\Lambda_L^* \coloneq \Hom(S^1, T_L)$ to denote the cocharacter lattice.
We can compose an element $b \in \Lambda_L^*$ with an element $\mu \in \Lambda_L$ to get a homomorphism $\mu \circ b \colon S^1 \to S^1$.
We let $\mu(b) \in \Z$ be the integer such that $\mu \circ b = (-)^{\mu(b)}$.
Let $\mathfrak{t}_L \subset \mathfrak{l}$ denote the real Cartan subalgebra associated to the maximal torus $T_L$.
Often, we want to identify $\Lambda_L$ and $\Lambda_L^*$ as subsets of $\mathfrak{t}_L^*$ and $\mathfrak{t}_L$ respectively.
To avoid confusion, we introduce the following notation:
\begin{align}\label{eq:identification-charater-lattice-dual-Cartan-alg}
    \Lambda_L &\hookrightarrow \mathfrak{t}_L^* \qquad \mu \mapsto \dot{\mu} \coloneq -\iu \mu_* \\
    \Lambda_L^* &\hookrightarrow \mathfrak{t}_L \qquad b \mapsto \dot{b} \coloneq b_*(\iu),
\end{align}
and note that they are related via the formulas
\begin{align}\label{eq:Lattice-identification}
    \mu(\exp_L({-})) &= \eu^{\iu \dot{\mu}(-)} \\
    b(\eu^{\iu t}) &= \exp_L(t\dot{b}).
\end{align}
In this paper, a weight will be used to refer to an element of $\Lambda_L$, and an infinitesimal weight will be used to refer to an element in $\mathfrak{t}_L^*$.
An infinitesimal weight $\lambda \in \mathfrak{t}_L^*$ integrates to a character of $T_L$ if and only if $\lambda(\ker \exp_{T_L}) \subseteq 2\pi\Z$.
Equivalently, $\lambda(\dot{b}) \in \Z$ for every cocharacter $b \in \Lambda_L^*$.
In this case, the character is uniquely determined by $\exp_{T_L}(X) \mapsto \eu^{\iu\lambda(X)}$ for all $X \in \mathfrak{t}_L$.

For a representation $\rho \colon L \to \U(V)$, we write $\Wt(\rho) \subset \Lambda_L$ to denote the set of weights of $\rho$, and $\iWt(\rho) \subset \mathfrak{t}_L^*$ to denote the corresponding set of infinitesimal weights.
To introduce notation, this means that we can split $V$ as
\begin{align}
    V &= \bigoplus_{\mu \in \Wt(\rho)} V_{\mu}, \text{ where } \\
    V_{\mu} &= \{v \in V \mid \rho(t)v = \mu(t)v, \text{ for all } t \in T_L\}.
\end{align}
We let $\Phi_L \subset \Lambda_L$ denote the \emph{roots} of $L$, i.e.\ $\Phi_L$ is the set of nontrivial weights for the complexified adjoint representation $\Ad_L^{\C} \colon L \to \U(\mathfrak{l}_{\C})$. We write the corresponding root decomposition of the complexified Lie algebra $\mathfrak{l}_{\C}$ as
\begin{align}\label{eq:root-space-decomp}
    \mathfrak{l}_{\C} = (\mathfrak{t}_L)_{\C} \oplus \bigoplus_{\alpha \in \Phi_L} \mathfrak{l}_{\alpha}.
\end{align}
A nonzero form \(\nu \in \mathfrak{t}_L^*\) is an \emph{infinitesimal root} if and only if there exists a nonzero \(Y \in \mathfrak{l}_{\C}\) such that \([X,Y] = \iu\nu(X)Y\) for every \(X \in \mathfrak{t}_L\).
For \(\nu = \dot{\alpha}\), the vectors \(Y\) satisfying this identity form the root space \(\mathfrak{l}_{\alpha}\).
The only infinitesimal roots on the line spanned by \(\dot{\alpha}\) are \(\dot{\alpha}\) and \(-\dot{\alpha}\).
Choose $V_0 \in \mathfrak{t}_L$ such that $\dot{\alpha}(V_0) \neq 0$ for all $\alpha \in \Phi_L$, and define the corresponding set of positive roots by $\Phi_L^{+} \coloneq \{\alpha \in \Phi_L \mid \dot{\alpha}(V_0) > 0\}$.
The simple roots are those $\alpha \in \Phi_L^+$ that cannot be written as a pointwise product of two characters in $\Phi_L^+$.
We denote them by $\alpha_1, \dots, \alpha_{\ell}$.
The corresponding infinitesimal roots $\dot{\alpha}_1, \dots, \dot{\alpha}_{\ell}$ form a basis of the subspace of $\mathfrak{t}_L^*$ consisting of linear forms that vanish on the center $\LieCenter(\mathfrak{l})$ of $\mathfrak{l}$.
It follows that $\ell = \dim(\mathfrak{t}_L) - \dim(\LieCenter(\mathfrak{l}))$.
For each root $\alpha$, its coroot $\alpha^\vee \in \Lambda_L^*$ is the unique cocharacter whose infinitesimal vector $\dot{\alpha}^\vee \in \mathfrak{t}_L$ is perpendicular to $\ker\dot{\alpha}$ and satisfies $\dot{\alpha}(\dot{\alpha}^\vee)=2$ (the factor of $2$ is motivated by the reflection formula~\eqref{eq:formula-for-Weyl-action} below).
The coroots $\alpha_1^\vee,\dots,\alpha_\ell^\vee$ of the simple roots are called the simple coroots.
Their infinitesimal vectors form a basis of the orthogonal complement of \(\LieCenter(\mathfrak l)\) in \(\mathfrak t_L\).
\medbreak
Let \(\Normalizer_L(T_L)\) denote the normalizer of the maximal torus \(T_L\) in \(L\).
The Weyl group is \(\mathcal{W}_L \coloneq \Normalizer_L(T_L)/T_L\).
It is a finite group which acts on $T_L$ by conjugation and hence on $\mathfrak{t}_L$ by the adjoint action.
Furthermore, this induces actions on $\Lambda_L, \Lambda_L^*$ and $\mathfrak{t}_L^*$.

The order of the Weyl group has a topological interpretation in terms of the manifold \(L/T_L\).
\begin{prop}[see e.g. {\cite[Proposition~5.3]{DwyerWilkerson1998}}]\label{prop:flag-euler-characteristic}
  Let \(L\) be a compact connected Lie group with maximal torus \(T_L\) and Weyl group \(\mathcal{W}_L\).
  Then \(\chi(L/T_L) = \abs{\mathcal{W}_L}\).
\end{prop}

The Weyl group is generated by the reflections $s_{\alpha_i}$ associated to the simple roots $\alpha_i$.
Given a root $\alpha$, the element $s_{\alpha}$ acts on $\Lambda_L$, respectively on $\mathfrak{t}_L^*$, by
\begin{align}\label{eq:formula-for-Weyl-action}
    s_{\alpha}(\mu) &= \mu\,\alpha^{-\mu(\alpha^{\vee})} \qquad \mu \in \Lambda_L, \\
    s_{\alpha}(\lambda) &= \lambda - \lambda(\dot{\alpha}^{\vee}) \dot{\alpha} \qquad \lambda \in \mathfrak{t}_L^*,
\end{align}
and analogously on $\Lambda_L^*$ and $\mathfrak{t}_L$.
In particular, \(s_{\alpha}\) acts on $\mathfrak{t}_L^*$ as the reflection along the hyperplane $\{\lambda\in\mathfrak t_L^* \mid \lambda(\dot\alpha^\vee)=0\}$, and likewise for $\mathfrak{t}_L$.
The hyperplanes associated to all roots partition the complement of these hyperplanes in $\mathfrak{t}_L^*$ and $\mathfrak{t}_L$ into open connected subsets of $\mathfrak{t}_L^*$ and $\mathfrak{t}_L$, the closures of which are the Weyl chambers.
The choice of positive roots $\Phi_L^+$ above determines the dominant Weyl chamber
\begin{align}
    (\mathfrak{t}_L^*)^+ = \{\lambda \in \mathfrak{t}_L^* \mid \lambda(\dot{\alpha}^{\vee}_i) \geq 0, \text{ for all } i \in \{1, \hdots, \ell\}\}
\end{align}
of $\mathfrak{t}_L^*$, and analogously determines the dominant Weyl chamber of $\mathfrak{t}_L$.
Elements of the dominant Weyl chamber are called dominant.
In case there are multiple groups involved, we will sometimes use the terminology \enquote{$L$-dominant} to avoid confusion.
We say that an element $\nu \in \mathfrak{t}_L^*$ is \emph{algebraically integral} if
\begin{align}\label{eq:integral-weights}
    \nu(\dot{\alpha}^{\vee}) \in \Z, \qquad \text{for every root $\alpha \in \Phi_L$},
\end{align}
and we denote the set of algebraically integral forms by $P_L \subset \mathfrak{t}_L^*$.
Since the Weyl group permutes the coroots, it preserves $P_L$.
It suffices to check this condition on the simple coroots, since every vector $\dot{\alpha}^\vee$ is an integer linear combination of the vectors $\dot{\alpha}_i^\vee$.
For every weight $\mu \in \Lambda_L$, the associated infinitesimal weight $\dot{\mu}$ is algebraically integral, that is, $\dot{\Lambda}_L \subseteq P_L$.
We let $P_L^+ \coloneq \{\nu \in \mathfrak{t}_L^* \mid \nu(\dot{\alpha}_i^\vee) \in \Z_{\geq 0} \text{ for every } i=1,\ldots,\ell\} \subset \mathfrak{t}_L^*$, that is, the set of dominant algebraically integral forms.
\medbreak
Moreover, every Weyl orbit in \(\mathfrak t_L\), respectively \(\mathfrak t_L^*\), meets the corresponding dominant Weyl chamber in exactly one point.
The Weyl group $\mathcal{W}_L$ preserves the set of weights $\Wt(\rho) \subset \Lambda_L$ for any finite dimensional unitary representation $\rho \colon L \to \U(V)$.
Furthermore, $\dim(V_{\mu}) = \dim(V_{w\mu})$, for every \(\mu \in \Wt(\rho)\) and $w \in \mathcal{W}_L$.
\medbreak
Let \(p\colon L'\to L\) be any covering of Lie groups, and use \(p_*\) to identify \(\operatorname{Lie}(L')\) with \(\mathfrak l\).
For a finite-dimensional unitary representation \(\rho\colon L'\to\U(V)\), we write \(\iWt(\rho)\) for the set of forms \(\nu\in\mathfrak t_L^*\) for which some nonzero \(v\in V\) satisfies \(\rho_*(X)v=\iu\nu(X)v\) for every \(X\in\mathfrak t_L\).
We call \(\lambda \in \iWt(\rho)\) the \emph{highest infinitesimal weight} of \(\rho\) if it is the greatest element of \(\iWt(\rho)\) in the root order, that is, if \(\lambda - \nu \in \sum_{i=1}^{\ell} \Z_{\geq 0}\,\dot{\alpha}_i\) for every \(\nu \in \iWt(\rho)\).
Now we state the highest weight theorem in its group form:
\begin{thm}[{\cite[Theorem~5.5 and the proof of Theorem~5.110]{Knapp2002}}]\label{thm:highest-weight}
  Let \(L\) be a compact connected Lie group with universal covering group \(\widetilde L\).
  Every irreducible finite-dimensional unitary representation \(\rho\) of \(\widetilde L\) has a unique highest infinitesimal weight \(\lambda_\rho\in P_L^+\).
  The map \([\rho]\mapsto\lambda_\rho\) is a bijection from the isomorphism classes of such representations onto \(P_L^+\).
\end{thm}

The element $\rho_L \in \mathfrak{t}_L^*$, defined by
\begin{equation}\label{eq:def-of-Weyl-vector}
    \rho_L \coloneq \frac{1}{2} \sum_{\alpha \in \Phi_L^+} \dot{\alpha} \in \mathfrak{t}_L^*,
\end{equation}
is called the Weyl vector of $L$.
It follows from the formula in \eqref{eq:formula-for-Weyl-action} that $\rho_L(\dot{\alpha}_i^{\vee}) = 1$, for all $i \in \{1, \hdots, \ell\}$, and in particular $\rho_L \in P_L^+$.
Let \(\widehat{\Ad}_L \colon \overline{L} \to \Spin(\mathfrak{l})\) be the lift of the adjoint representation of \(L\), where \(\overline{L} = L\) if the induced map \((\Ad_L)_* \colon \pi_1(L) \to \pi_1(\SO(\mathfrak{l}))\) is zero, and otherwise \(\overline{L} \to L\) is the connected double cover corresponding to the kernel of \((\Ad_L)_*\).
Let \(\eta \colon \Spin(\mathfrak l) \to \U(\Sigma_{\mathfrak l})\) be the full complex spin representation.
Each positive root \(\alpha\) contributes a choice of \(\pm\dot\alpha/2\) to a spin weight.
Writing \(S\) for the set of positive roots assigned a minus sign, we obtain
\begin{equation}\label{eq:spin-rep-AdK}
    \iWt(\eta \circ \widehat{\Ad}_L)
    = \set{\rho_L - \sum_{\alpha\in S}\dot\alpha \given S\subseteq\Phi_L^+}.
\end{equation}
Taking all signs positive (\(S = \emptyset\)) gives the highest infinitesimal weight \(\rho_L\).
The Weyl vector \(\rho_L\) integrates to the highest weight \(\widetilde{\rho_L}\) on the maximal torus of \(\overline L\).
Pullback along any covering \(L' \to \overline L\) preserves the highest infinitesimal weight \(\rho_L\).

\subsection{The presentation \texorpdfstring{$G/K$}{G/K}} \label{subsec:presentation-G/K}
Let $X$ be a compact simply-connected symmetric space.
In this section, we fix a suitable presentation $\slfrac{G}{K}$ of~$X$, together with compatible positive root systems for~$K$ and~$G$ and the corresponding fundamental representations of~$G$.
The terminology and choices from this section remain fixed throughout the proof of \cref{thm:existence-detecting-Cartan-datum} given in the remaining subsections of \cref{sec3:construction-cartan-datum}.
We use the terminology and notation from \cref{subsec:representation-theory-backgroud} without further mention.

Let $G/K$ be a symmetric presentation of the symmetric space~$X$ with~$G$ compact and simply connected, and $K \coloneq G^{\sigma}$, where $\sigma \colon G \to G$ is the involution defining the symmetric presentation.
\begin{rem}
    The reader should be aware that $K$ need not be semisimple, i.e.\ it might have a positive dimensional center, which sometimes means we have to go through more involved arguments in the proofs below.
    For example, we might present complex projective space as
    \begin{equation}
        \CP^n = \frac{\SU(n+1)}{\mathrm{S}(\U(1) \times \U(n))}.
    \end{equation}
    In fact, for \(n\geq 1\), every homogeneous presentation \(\CP^n=G/K\) with \(G\) compact and simply connected has \(\dim \GroupCenter(K)=1\).
    Indeed, since \(\pi_2(G)=\pi_1(G)=0\) and \(\CP^n\) is simply connected, the homotopy exact sequence of \(K\to G\to\CP^n\) shows that \(K\) is connected and that \(\pi_1(K)\cong\pi_2(\CP^n)\cong\Z\).
    For a compact connected Lie group, the dimension of its center equals the rank of its fundamental group.
\end{rem}

We introduce the notation
\begin{equation}
  r=\rank(G), \quad s=\rank(K), \quad \text{and} \quad q=r-s.
\end{equation} \medbreak
Let $T_K \subset K$ be a maximal torus for $K$.
There is a unique maximal torus $T_G$ of $G$ that contains $T_K$ \cite[Proposition VII.3.2]{Loosii}.
Since $\sigma$ acts as the identity on $T_K$, we also have that $\sigma(T_G)$ is a maximal torus of $G$ containing $T_K$, and so by uniqueness we conclude that $\sigma(T_G) = T_G$.
We denote the involved Lie algebras by
\begin{equation}
  \mathfrak{k}=\operatorname{Lie}\brackets{K}, 
  \quad \mathfrak{g}=\mathfrak{k}\oplus \mathfrak{p}=\operatorname{Lie}\brackets{G},
  \quad \mathfrak{t}_G=\operatorname{Lie}\brackets{T_G}\subseteq \mathfrak{g},
  \quad \text{and} \quad \mathfrak{t}_K=\mathfrak{t}_G^\sigma=\operatorname{Lie}\brackets{T_K}\subseteq \mathfrak{k},
\end{equation}
where \(\mathfrak k=\ker(\mathd \sigma_e-\id)\) and \(\mathfrak p \coloneq \ker(\mathd \sigma_e+\id)\).
Since $T_G$ is the unique maximal torus of $G$ containing $T_K$, the centralizer of $\mathfrak{t}_K$ in $\mathfrak{g}$ is $\mathfrak{t}_G$.
By the root space decomposition \eqref{eq:root-space-decomp} for \(G\), each $\dot{\alpha}$ with $\alpha\in\Phi_G$ therefore restricts nontrivially to $\mathfrak{t}_K$.
This means we can choose $V_0\in\mathfrak{t}_K$ such that $\dot{\alpha}(V_0)\neq 0$ for every $\alpha\in\Phi_G$.
We define the compatible positive roots of~$G$ and~$K$ by this same $V_0$, meaning that we put:
\begin{equation}
  \Phi_G^+=\set{\alpha\in \Phi_G\given \dot{\alpha}\brackets{V_0}>0} \quad \text{and} \quad
  \Phi_K^+=\set{\beta\in \Phi_K\given \dot{\beta}\brackets{V_0}>0}. 
\end{equation}
Let $\alpha_1,\dots,\alpha_r\in \Phi_G^+$ and $\beta_1, \hdots, \beta_{s'} \in \Phi_K^+$ be the induced simple roots of $G$, respectively $K$, where $s' = s - \dim(\LieCenter(\mathfrak{k}))$.
We write $\alpha_1^\vee,\dots,\alpha_r^\vee \in \Lambda_G^*$ and $\beta_1^{\vee}, \hdots, \beta_{s'}^{\vee} \in \Lambda_K^*$ for the corresponding simple coroots.
Since \(G\) is compact and simply connected, \(\mathfrak g\) is semisimple, so the infinitesimal simple coroots form a basis of \(\mathfrak t_G\).
The \emph{fundamental weights} \(\omega_1,\dots,\omega_r\in\mathfrak t_G^*\) are the dual basis, characterized by \(\omega_j(\dot{\alpha}_i^\vee)=\delta_{ij}\) for all $i,j\in \set{1,\dots,r}$.
We denote by
\begin{equation} \label{eq:fundamental-representations}
  \rho_j\colon G \To{} \U\brackets{V_j}, \quad j\in \set{1,\dots,r}, 
\end{equation}
the fundamental representations with highest infinitesimal weights \(\omega_j\), given by \cref{thm:highest-weight} since \(G\) is simply connected.
We orient $T_G$ so that the basis $\omega_1, \hdots, \omega_r$ is positively oriented.

Since the Weyl vector $\rho_G$ from \eqref{eq:def-of-Weyl-vector} satisfies \(\rho_G(\dot{\alpha}_i^{\vee}) = 1\) for all $i \in \{1, \hdots, r\}$, it can be written as \(\rho_G = \omega_1 + \hdots + \omega_r.\)

The automorphism \(\sigma \colon G \to G\) satisfies \(\sigma(T_G)=T_G\) and thus \(\sigma\) permutes the roots.
As \(\mathd\sigma_e\) fixes \(V_0\in\mathfrak t_K\), the corresponding infinitesimal roots have the same value at \(V_0\), so this permutation preserves \(\Phi_G^+\).
Hence, we find that $\sigma$ induces a permutation of the fundamental weights and therefore permutes the isomorphism classes of the associated fundamental representations.
Denote this permutation by $\tau$, so that $\rho_{\tau(i)}\,\cong \,\rho_i\circ\sigma$.
The fundamental weights form a basis of $\mathfrak t_G^*$, and since $\mathfrak{t}_K= \mathfrak{t}_G^{\sigma}$, we see that the fixed subspace of $\mathfrak{t}_G^{*}$ under the action of $\sigma$ also has dimension $\dim \mathfrak{t}_K = s$.
The sums of the fundamental weights over the individual \(\tau\)-orbits form a basis of the fixed subspace, so there are \(s\) orbits.
Since \(\tau\) is an involution, each orbit has one or two elements.
Counting one index per orbit leaves \(r-s=q\) indices, one for each two-element orbit.
Choose an ordered set~$\mathcal I$ containing one index in each orbit and let $\mathcal O$ be its complement.
Then
\begin{equation}
  |\mathcal I|=s, \quad |\mathcal O|=q, \quad \text{and} \quad \mathcal I\cup \mathcal O=\set{1,\dots,r}.
\end{equation} \medbreak
In the construction of the Cartan datum in \cref{subsec:construction-Cartan-datum}, the fundamental representations~$\rho_j$ with $j\in \mathcal O$ will define the~$G$-modules, and the fundamental representations~$\rho_j$ with $j\in \mathcal I$ will give rise to the $\Z/2\Z$-graded $\widehat{K}$-module $W$ as in the definition of a Cartan datum in \cref{def:Cartan-datum}.
\medbreak
For a torus \(T\), let \(\RepRing(T)\) denote its complex representation ring.
For each character \(\mu\in\Hom(T,S^1)\), we write \([\mu]\in\RepRing(T)\) for the class of the corresponding one-dimensional representation.
These classes form a \(\Z\)-basis of \(\RepRing(T)\) and satisfy \([\mu][\nu]=[\mu\nu]\).
For a representation $\rho \colon K \to \U(V)$ we introduce the notation $\chi_{\rho} \coloneqq [\rho\vert_{T_K}] \in \RepRing(T_K)$, and we call $\chi_{\rho}$ the character of~$\rho$.
With the corresponding weight decomposition $V = \bigoplus_{\mu \in \Wt(\rho)} V_{\mu}$, we can write
\begin{align}\label{eq:defi-of-chi}
    \chi_{\rho} = \sum_{\mu \in \Wt(\rho)} \dim(V_{\mu})[\mu] \in \RepRing(T_K).
\end{align}
For every $j \in \set{1,\dots,r}$, we can restrict the fundamental representations $\rho_j$ of $G$ from \eqref{eq:fundamental-representations} to obtain elements in $\RepRing(T_K)$, which we write as
\begin{equation} \label{eq:definition-f_j}
  \chi_j\coloneqq \chi_{\rho_j} \in \RepRing(T_K),
\end{equation}
to simplify notation.
Now, recall that we are actually interested in $\widehat{K}$-representations $\rho \colon \widehat{K} \to \U(V)$, where $q_K \colon \widehat{K} \to K$ is the double covering introduced in \cref{subsec:cartan-datum}.
Let~$T_{\widehat{K}} \coloneq (q^{-1}(T_K))^0$ be the corresponding maximal torus of $\widehat{K}$.
By precomposing with $q_K$, we will always view $\RepRing(T_K) \subset \RepRing(T_{\widehat{K}})$.
Since \(G\) is simply connected, \(\Ad_G\) admits a lift \(\widehat{\Ad}_G\colon G\to\Spin(\mathfrak g)\).
View \(\Spin(\mathfrak k)\) and \(\Spin(\mathfrak p)\) as commuting subgroups of \(\Spin(\mathfrak g)\) via the orthogonal decomposition \(\mathfrak g=\mathfrak k\oplus\mathfrak p\).
For \((k,a)\in\widehat K=K\times_{\SO(\mathfrak p)}\Spin(\mathfrak p)\), the element \(a\) lifts \(\iota(k)\), so the spin covering sends \(\widehat{\Ad}_G(k)a^{-1}\) to \(\Ad_K(k)\oplus\id_{\mathfrak p}\).
Thus the product lies in \(\Spin(\mathfrak k)\), and we define
\[
    \widehat{\Ad}_K\colon\widehat K\longrightarrow\Spin(\mathfrak k)
    \qquad (k,a)\longmapsto\widehat{\Ad}_G(k)a^{-1},
\]
which one verifies to be a group homomorphism using the fact that \(\Spin(\mathfrak{k})\) and \(\Spin(\mathfrak{p})\) are commuting subgroups of \(\Spin(\mathfrak{g})\).
By \eqref{eq:spin-rep-AdK}, the Weyl vector \(\rho_K\) is the highest infinitesimal weight of \(\eta\circ\widehat{\Ad}_K\), so the corresponding character \(\widetilde{\rho}_K\in\Lambda_{\widehat K}\) integrates \(\rho_K\).
\medbreak
Lastly, by \cref{def:chern-character-of-covering}, the $T_K$-principal bundle $G \to G/T_K$ gives a ring homomorphism
\begin{align}
    \ch^{T_{\widehat{K}}} \colon \RepRing(T_{\widehat{K}}) \to \HZ^{\mathrm{ev}}(G/T_K;\R),
\end{align}
whose value on the class \([\mu]\) of a character \(\mu\in\Lambda_{\widehat K}\) is
\begin{align}
    \ch^{T_{\widehat{K}}}([\mu]) = \exp\bigl(\frac{1}{2} c_1(L_{\mu^2})\bigr),
\end{align}
where \(L_{\mu^2}\) is the line bundle associated to the descended character \(\mu^2\) of \(T_K\).
This follows from \eqref{eq:covering-character-power} with \(m=2\).

\subsection{Construction of a Cartan datum on~\texorpdfstring{$\slfrac{G}{K}$}{G/K}} \label{subsec:construction-Cartan-datum}
In this section we construct a Cartan datum on $X\cong\slfrac{G}{K}$, and in \cref{subsec:degree-detection} and \cref{subsec:scalar-curv-detecting}, we prove that this Cartan datum is degree- and scalar curvature detecting (see \cref{prop:degree-detecting} and \cref{prop:scalar-curvature-detecting}).
\medbreak
As defined in \cref{sec:cartan-criterion}, a Cartan datum $\brackets{W;\set{V_j}_{j\in \mathcal O}}$ is called degree detecting if
\[
 \grch^{\widehat K}(W) \smile \prod_{j\in \mathcal O}\eta_{V_j} = a[X]^*\in \HZ^*(X;\R)
\]
for a non-zero constant~$a\in \R$ (see \cref{def:Cartan-datum} and \cref{def:degree-scalar-curvature-detecting}).
Recall that $\eta_{V_j} \in \HZ^{\mathrm{odd}}(X; \R)$ are the odd Chern characters associated to the~$G$-modules~$V_j$ from \cref{const:G-modules-and-vector-bundles}.\medbreak
Let $\Psi$ be the \emph{twisted Weyl map}
\begin{align}
    \Psi \colon G/T_K \times T_K &\to G \\
    (gT_K, t) &\mapsto gt \sigma(g)^{-1},
\end{align}
and let $\pi \colon G/T_K \to G/K$ be the $K/T_K$ fiber bundle corresponding to the projection.
We write $T_{\pi} \to G/T_K$ for the vertical tangent bundle of $\pi$.
We use the map
\begin{equation} \label{eq:map-cohomology-of-G-to-G/K}
  \HZ^*\brackets{G;\R} \To{\Psi^*} \HZ^*(G/T_K\times T_K; \R) \To{/[T_K]} \HZ^*(G/T_K;\R) \To{\pi_!} \HZ^*(G/K;\R)
\end{equation}
to geometrically construct the orientation class on $X$, which will then give us a candidate for a degree- and scalar-curvature-detecting Cartan datum on~$X$. Here $u/[T_K]$ denotes the slant product with the fundamental class of the second factor and the Gysin map $\pi_!$ denotes integration over the oriented fiber $K/T_K$.
\medbreak
We outline this procedure here.
First, the map $\Psi$ has nonzero degree (see \cref{lem:Phi-non-zero-degree}).
Hence the image of the orientation class of~$G$ along the map in \eqref{eq:map-cohomology-of-G-to-G/K} is a non-trivial multiple of the orientation class of~$\slfrac{G}{K}$.
Next, the Atiyah--Hodgkin Theorem implies that $\cho(\rho_1) \smile \dots \smile\cho(\rho_r)$ is a nonzero multiple of the orientation class of~$G$, and an explicit calculation yields that
\begin{equation} \label{eq:orientation-class-on-G/TK}
    (\Psi^*[G]^*)/[T_K]= c\,e\brackets{T_\pi}\smile  \ch^{T_{\widehat{K}}} \brackets{\slfrac{J_G}{\Delta_K}} \smile \pi^* \brackets[\Big]{\prod_{j\in \mathcal O} \eta_{V_j}} \in \HZ^*\brackets{\slfrac{G}{T_K};\R}
\end{equation}
for a suitable non-zero constant $ c \in \R$ (see \cref{lem:orientation-class-on-G/TK} and the proof of \cref{prop:degree-detecting} below).
Here, $J_G \in \RepRing(T_K) \subset \RepRing(T_{\widehat{K}})$ and $\Delta_K \in \RepRing(T_{\widehat{K}})$ are defined as
\begin{align} \label{eq:def-JG-DeltaK}
    J_G \coloneqq \det{\bigl(\partial_{b_i}\chi_a\bigr)_{a\in \mathcal{I};1\leq i\leq s}} \in \RepRing(T_K) \quad \text{and} \quad
    \Delta_K \coloneqq [\widetilde{\rho_K}] \prod_{\alpha \in \Phi_K^+} (1 - [\alpha^{-1}]) \in \RepRing(T_{\widehat{K}}),
\end{align}
where $\chi_a$ is as in \eqref{eq:definition-f_j}, $b_1,\dots,b_s$ form a $\Z$-basis of~$\Lambda^*_K$ such that the induced basis of $\mathfrak{t}_K$ is positively oriented, and $\partial_b$ is the map defined for every $b \in \Lambda_K^*$ via
\begin{equation}
    \partial_b\colon \RepRing(T_K) \To{} \RepRing(T_K), \quad [\mu] \Mapsto \mu(b)[\mu],
\end{equation}
where $\mu$ ranges over the characters of $T_K$.
To explain the notation, let $\dot b=b_*(\iu)\in\mathfrak t_K$ be the vector corresponding to $b$.
Since $\exp(t\dot b)=b(\eu^{\iu t})$, we have $\mu(x\exp(t\dot b))=\mu(x)\eu^{\iu t\mu(b)}$ for every $x\in T_K$.
Thus, on characters, $\partial_b$ is the normalized directional derivative along $\dot b$,
\[
    \frac{1}{\iu}\left.\frac{\mathd}{\mathd t}\right|_{t=0}\mu\bigl(x\exp(t\dot b)\bigr)
    =\mu(b)\mu(x) \eqcolon (\partial_b[\mu])(x).
\]
The element $\Delta_K$ is called the Weyl denominator, and can also formally be written as
\begin{align}
    \Delta_K = \prod_{\alpha \in \Phi_K^+} \bigl ([\alpha^{1/2}] - [\alpha^{-1/2}] \bigr ).
\end{align}
By inspecting formula \eqref{eq:orientation-class-on-G/TK}, we see that we need to find representations $\rho_W^{\epsilon} \colon \widehat{K} \to \U(W^{\epsilon})$, for $\epsilon \in \{0, 1\}$ such that
\begin{align}
    \pi^{*}\grch^{\widehat{K}}(W) =\pi^{*}\ch^{\widehat{K}}(W^{0} - W^1) = \ch^{T_{\widehat{K}}}(J_G/\Delta_K). 
\end{align}
However, since the $T_K$ principal bundle $G \to G/T_K$ induces a reduction of the $K$-principal bundle $\pi^*G \to G/T_K$, we get by naturality of the Chern character that
\begin{align}
    \pi^{*}\ch^{\widehat{K}}(W^{0} - W^1) = \ch^{T_{\widehat{K}}}(W^0\vert_{T_{\widehat{K}}} - W^1\vert_{T_{\widehat{K}}}) \overset{\eqref{eq:defi-of-chi}}{=} \ch^{T_{\widehat{K}}}( \chi_{\rho_W^0}-\chi_{\rho_W^1}).
\end{align}
Hence, we see that it suffices to find representations $\rho_W^{\epsilon} \colon \widehat{K} \to \U(W^{\epsilon})$ such that
\begin{equation}\label{eq:dersired-characters}
    \chi_{\rho_W^0}-\chi_{\rho_W^1} = J_G/\Delta_K.
\end{equation}
This is precisely what the below construction does.
 
\begin{const}[Construction of the Cartan datum on $\slfrac{G}{K}$] \label{const:Cartan-datum-on-G/K}
  Write $J_G = \sum_{\mu \in \Lambda_K} a_{\mu} [\mu]$.
  First, we show that $J_G$ is $\mathcal{W}_K$-anti-invariant, meaning that for each $w \in \mathcal{W}_K$, we have that $wJ_G=\sum_{\mu \in \Lambda_K} a_{\mu} [w(\mu)] = \det(w) J_G$.
  It follows from the definition that for any $f \in \RepRing(T_K)$, we have that $w(\partial_b f) = \partial_{wb} (wf)$.
  Since $\chi_a$ is a character of a $K$-representation, we have that $w\chi_a = \chi_a$.
  Hence, we compute that
  \begin{align}
      w(J_G) = \det{\bigl(w(\partial_{b_i}\chi_a)\bigr)_{i,a}} = \det{\bigl(\partial_{wb_i}w\chi_a\bigr)_{i,a}} = \det{\bigl(\partial_{wb_i}\chi_a\bigr)_{i,a}} = \det(w)J_G. 
  \end{align}
   Weyl anti-invariance implies that $J_G$ has zero coefficients on singular Weyl orbits. Indeed, if $s_{\alpha}\mu = \mu$ for some $\alpha$, then $a_{\mu}= 0$.
   We also see that for each element $w\mu \in \mathcal{W}_K\mu$ in a regular Weyl orbit, we have that the coefficient $ a_{w\mu}$ is given by $a_{w\mu} = \det(w)\hspace{0.5mm} a_{\mu}$.
   Hence, if we let $D \coloneq \{\nu \in \supp(J_G) \subset \Lambda_K \mid \nu(\beta_i^{\vee}) \geq 1, \text{ for every } i\}$, then we can write
  \begin{align} \label{eq:JG_and_m_nu}
      J_G = \sum_{\nu \in D} a_{\nu} \sum_{w \in \mathcal{W}_K} \det(w) [w(\nu)].
  \end{align}
    Since $\rho_K(\dot{\beta}_i^{\vee}) = 1$ for every $i$, we see that $(\dot{\nu} - \rho_K)(\dot{\beta}_i^{\vee}) = \nu(\beta_i^{\vee}) - 1 \geq 0$.
    Thus, by \cref{thm:highest-weight}, every \(\lambda_{\nu} \coloneqq \dot{\nu} - \rho_K\) determines an irreducible finite-dimensional unitary representation \(R^{\lambda_{\nu}}\colon \widetilde{K} \to \U(V^{\lambda_{\nu}})\), where \(p_K\colon \widetilde{K} \to K\) is the universal covering group.
    Now we want to show that this representation descends to a representation of $\widehat{K} = K \times_{\SO(\mathfrak{p})} \Spin(\mathfrak{p})$ on which $z= [1, -1]$ acts as $-\id$.
    To this end, note that because $\widetilde{K}$ is simply connected, we have that the isotropy representation $\iota \circ p_K \colon \widetilde{K} \to \SO(\mathfrak{p})$ has a unique lift $\tilde{\iota} \colon \widetilde{K} \to \Spin(\mathfrak{p})$.
    Letting $\Gamma : = \ker(p_K)$, we see that for each $\gamma \in \Gamma$, $\tilde{\iota}(\gamma) \in \{\pm \id \}$.
    We can find a convenient presentation of $\widehat{K}$ by noticing that the kernel of the surjective homomorphism
    \begin{align}
        \widetilde{K} \times \{\pm 1\} &\to \widehat{K} \\
        (u, \delta) & \mapsto [(p_K(u), \delta \tilde{\iota}(u))]
    \end{align}
    is precisely $\{(\gamma, \tilde{\iota}(\gamma)) \mid \gamma \in \Gamma\}$.
    In \cref{lem:Reps-giving-W-well-defined} below, we show that the representation
    \begin{align}\label{eq:Reps-giving-W}
        \widehat{K} \cong \frac{\widetilde{K} \times \{\pm 1\}}{\{ (\gamma, \tilde{\iota}(\gamma)) \mid \gamma \in \Gamma\}} &\to \U(V^{\lambda_{\nu}}) \\
        {[(u, \delta)]} &\mapsto \delta R^{\lambda_{\nu}}(u)
    \end{align}
    is well defined.
    Note that under this representation, the element $z=(e, -1) \in \widehat{K}$ acts as $-\id$.
    These representations are now going to allow us to define our Cartan datum.
    Note that the Weyl character formula gives that
    \begin{align}
        \chi_{\lambda^{\nu}} \coloneq \chi_{V^{\lambda_{\nu}}} = \frac{\sum_{w \in \mathcal{W}_K} \det(w) [w(\nu)]}{\Delta_K},
    \end{align}
    and consequently, we see that
    \begin{align}
        \frac{J_G}{\Delta_K} = \sum_{\nu \in D} a_{\nu} \frac{\sum_{w \in \mathcal{W}_K} \det(w) [w(\nu)]}{\Delta_K} = \sum_{\nu \in D} a_{\nu} \chi_{\lambda^{\nu}}.
    \end{align}
    Now, since some $a_\nu$ might be negative, we have that $\sum_{\nu \in D} a_{\nu} V^{\lambda_{\nu}}$ might not be an actual $\widehat{K}$-module, but only a virtual $\widehat{K}$-module (i.e., a difference of $\widehat{K}$-modules).
    To turn it into a single module, let $D^{\pm}$ consist of those $\nu \in D$ for which $a_{\nu}$ is positive, respectively negative, and put
    \begin{align}
        W^0 = \bigoplus_{\nu \in D^+} (V^{\lambda_{\nu}})^{\oplus a_{\nu}}, \qquad  W^1 = \bigoplus_{\nu \in D^-} (V^{\lambda_{\nu}})^{\oplus (-a_{\nu})}.
    \end{align}
    Let $W : = W^0 \oplus W^1$ be the corresponding $\Z/2\Z$ graded $\widehat{K}$-module, and for $\epsilon \in \{0, 1\}$, write $\rho_{W}^{\epsilon} \colon \widehat{K} \to \U(W^{\epsilon})$ for the induced representation.
    We are now in a position to define our Cartan datum.
    Note that by the previous discussion, we have that
    \begin{align}\label{eq:correct-chern-character}
        \pi^{*}\grch^{\widehat{K}}(W) = \ch^{T_{\widehat{K}}}(J_G/\Delta_K)
        \qquad\text{in }\HZ^{\mathrm{ev}}(G/T_K;\R).
    \end{align}
\end{const}
\begin{defi}\label{def:definition-of-our-Cartan-datum}
    We let $\mathbf{CD}_{G/K}$ denote the Cartan datum on $G/K$ given by:
    \begin{equation} \label{eq:Cartan-datum-on-G/K-definition}
        \mathbf{CD}_{G/K} \coloneq \brackets[\big]{W;\set{V_i}_{i\in \mathcal{O}}}.
    \end{equation}
\end{defi}

\begin{lem}\label{lem:Reps-giving-W-well-defined}
    The representation \eqref{eq:Reps-giving-W} is well defined.
\end{lem}
\begin{proof}
    Note that it suffices to show that $R^{\lambda_{\nu}}(\gamma) = \tilde{\iota}(\gamma)$ for all $\gamma \in \Gamma$.
    Note also that if this is done, then the element $z \in \widehat{K}$ acts as $-\id$.
    Since $\gamma = \exp_{\widetilde{K}}({V}) \in \Gamma$ is central in $\widetilde{K}$, we have by Schur's Lemma that $R^{\lambda_{\nu}}(\gamma)$ acts by a scalar, and by applying it to a highest weight vector, we see that this scalar equals $\widetilde{\lambda_{\nu}}(\gamma)$.
    Using \eqref{eq:Lattice-identification} and the definition of $\lambda_{\nu}$, we compute that
    \begin{align}
        R^{\lambda_{\nu}}(\gamma) = \widetilde{\lambda_{\nu}}(\gamma) = \eu^{\iu (\dot{\nu} - \rho_K)(V)} = \eu^{\iu \dot{\nu}(V)} \eu^{-\iu\rho_K(V)}.  
    \end{align}
    Since $\nu \in \Lambda_K$, we see by \eqref{eq:Lattice-identification} that
    \begin{align}
        \eu^{\iu \dot{\nu}(V)} = \nu(\exp_K(V)) = \nu(p_K(\exp_{\widetilde{K}}(V))) = \nu(p_K(\gamma)) = \nu(e_K) = 1.
    \end{align}
    Hence, it remains to show that $\eu^{-\iu\rho_K(V)} = \widetilde{\iota}(\gamma)$.
    First, we show that $\eu^{-\iu\rho_K(V)} = \widetilde{\Ad}_K(\gamma)$, where $\widetilde{\Ad}_K \colon \widetilde{K} \to \Spin(\mathfrak{k})$ is the lift of the adjoint representation $\Ad_K \colon K \to \SO(\mathfrak{k})$.
    Since $\Gamma = \ker({p_K})$, we note that $\widetilde{\Ad}_K(\gamma) \in \{\pm 1\}$.
    To determine this sign, we use that $\widetilde{\Ad}_K(\gamma)$ acts by precisely this sign on its corresponding spin representation $\Spin(\mathfrak{k}) \to \U(\Sigma_{\mathfrak{k}})$.
    Since $\rho_K$ is an infinitesimal weight for the representation $\widetilde{K} \to \U(\Sigma_{\mathfrak{k}})$ (see \eqref{eq:spin-rep-AdK}), applying $\widetilde{\Ad}_K(\gamma^{-1})$ to a weight vector for $\rho_K$ gives
    \begin{align}
        \widetilde{\Ad}_K(\gamma) = \widetilde{\Ad}_K(\gamma^{-1}) = \eu^{-\iu\rho_K(V)}.
    \end{align}
    Now, we show that $\widetilde{\Ad}_K(\gamma) = \widetilde{\iota}(\gamma)$.
    Since $\mathfrak{g} = \mathfrak{k} \oplus \mathfrak{p}$, we can consider the projection map $m \colon \Spin(\mathfrak{k}) \times \Spin(\mathfrak{p}) \to \Spin(\mathfrak{g})$, induced by taking the product in the Clifford algebra $\Cl(\mathfrak{g})$.
    Since $\Ad_G\vert_K = \Ad_K \oplus \iota$, we see that the map
    \begin{align}\label{eq:first-lift}
        \widetilde{K} \overset{\widetilde{\Ad}_K \times \widetilde{\iota}}{\xrightarrow{\hspace{7mm}}} \Spin(\mathfrak{k}) \times \Spin(\mathfrak{p}) \overset{m}{\xrightarrow{\hspace{3mm}}} \Spin(\mathfrak{g})
    \end{align}
    gives a lift of the map
    \begin{align}\label{eq:what-we-lift}
        \widetilde{K} \overset{p_K}{\xrightarrow{\hspace{3mm}}} K \subset G \overset{\Ad_G}{\xrightarrow{\hspace{3mm}}} \SO(\mathfrak{g}).
    \end{align}
    Since $G$ is simply connected, we get a lift $\widetilde{\Ad}_G \colon G \to \Spin(\mathfrak{g})$, which means that also the map
    \begin{align}\label{eq:second-lift}
        \widetilde{K} \overset{p_K}{\xrightarrow{\hspace{3mm}}} K \subset G \overset{\widetilde{\Ad}_G}{\xrightarrow{\hspace{3mm}}} \Spin(\mathfrak{g})
    \end{align}
    is a lift of \eqref{eq:what-we-lift}.
    Since $\widetilde{K}$ is connected, we get that $m \circ (\widetilde{\Ad}_K \times \widetilde{\iota}) = \widetilde{\Ad}_G \circ p_K$.
    Hence, for $\gamma \in \Gamma$, we see that $\widetilde{\Ad}_K(\gamma)\widetilde{\iota}(\gamma) = 1$, and since $\widetilde{\Ad}_K(\gamma)$ and $\widetilde{\iota}(\gamma)$ both belong to $\{\pm 1\}$, we have that $\widetilde{\Ad}_K(\gamma) = \widetilde{\iota}(\gamma)$.
    This completes the proof.
\end{proof}

The goal of the next two sections is to show that the Cartan datum $\mathbf{CD}_{G/K}$ is degree- and scalar curvature detecting.
However, before we do this, let's look at a few examples.

\begin{ex}[The equal rank case] \label{ex:equal-rank}
    If $G$ and $K$ have equal rank, then we get that $T_G = T_K$, $\abs{\mathcal{I}} = \rank(G)$ and $\abs{\mathcal{O}} =0$.
    Hence, the Cartan datum $\mathbf{CD}_{G/K}$ we get from \cref{const:Cartan-datum-on-G/K} has to be of the form $\{W; \emptyset\}$.
    In this example, we show that the $W$ we get from \cref{const:Cartan-datum-on-G/K} is the graded spinor module $W = \Sigma_{\mathfrak{p}}^+  \oplus \Sigma_{\mathfrak{p}}^-$ associated to the representation
    \begin{align}
        \widehat{K} \to \Spin(p) \to \U(\Sigma_{\mathfrak{p}}^+  \oplus \Sigma_{\mathfrak{p}}^-),
    \end{align}
    which means that this construction generalizes the classical method of proving that equal rank symmetric spaces are scalar rigid \cite{Goette2000}.
    To prove this, we first show that
    \begin{equation}\label{eq:J_G-equal-delta_G}
        J_G = \Delta_G,
    \end{equation}
     because this allows us to compute that
    \begin{align}
        J_G/\Delta_K &= \Delta_G/\Delta_K \\
        &= \frac{\prod_{\alpha \in \Phi_G^+} ([\alpha^{1/2}] - [\alpha^{-1/2}])}{\prod_{\alpha \in \Phi_K^+} ([\alpha^{1/2}] - [\alpha^{-1/2}])} \\
        &= \prod_{\alpha \in \Phi_G^+ \setminus \Phi_K^+} ([\alpha^{1/2}] - [\alpha^{-1/2}])  \\
        &= \chi_{\Sigma_{\mathfrak{p}^+}} - \chi_{\Sigma_{\mathfrak{p}^-}},
    \end{align}
    which is the identity we want to fulfill (see \eqref{eq:dersired-characters}).
    However, to conclude that $\Sigma_{\mathfrak{p}}^+  \oplus \Sigma_{\mathfrak{p}}^-$ is the actual $\widehat{K}$-module that comes out of \cref{const:Cartan-datum-on-G/K} requires the following argument.
    By \cref{const:Cartan-datum-on-G/K}, it follows that $W^0$ and $W^1$ have no common irreducible summand.
    Since $T_G = T_K$ and $\sigma$ fixes $K$ pointwise, there is an element $t_0 \in T_K = T_G$ such that $\sigma = \mathrm{conj}_{t_0}$.
    Note that this also implies that $t_0$ is in the center of $K$.
    Further, we see that $\Ad_{t_0}\vert_{\mathfrak{p}} = -\id_{\mathfrak{p}}$.
    Since $\dim \mathfrak{p}$ is even, we get that a lift of $-\id_{\mathfrak{p}}$ to $\Spin(\mathfrak{p})$ is, up to a sign, the Clifford volume element, which acts by different scalars on $\Sigma_{\mathfrak{p}}^+$ and $\Sigma_{\mathfrak{p}}^-$.
    Hence, we have found a central element $\tilde{t}_0 \in \widehat{K}$ which acts on $\Sigma_{\mathfrak{p}}^+$ and $\Sigma_{\mathfrak{p}}^-$ by different scalars, which implies that $\Sigma_{\mathfrak{p}}^+$ and $\Sigma_{\mathfrak{p}}^-$ have no common irreducible summand.
    Hence, we can conclude that $\chi_{W^0} = \chi_{\Sigma_{\mathfrak{p}}^+}$, and $\chi_{W^1} = \chi_{\Sigma_{\mathfrak{p}}^-}$.
    Now if $\widehat{K}$ is connected, we can immediately use the fact that the character of a representation uniquely determines the representation.
    If $\widehat{K}$ is not connected, then our assumption that $z$ should act as~$-\id$ fixes the potential ambiguity and we may conclude that $W = \Sigma_{\mathfrak{p}}$.
    \medbreak Now, we show \eqref{eq:J_G-equal-delta_G}.
    Since $T_G = T_K$, we find by the same argument as in \cref{const:Cartan-datum-on-G/K} that $J_G$ is actually $\mathcal{W}_G$-anti-invariant.
    This means that we can write $J_G$ as
    \begin{align}
        J_G = \sum_{\nu \in D_G} a_{\nu} \sum_{w \in \mathcal{W}_G} \det(w) [w(\nu)],
    \end{align}
    where $D_G \coloneq \{ \nu \in \supp(J_G) \subset \Lambda_G = \Lambda_K \mid \nu(\alpha_i^{\vee}) \geq 1, \text{ for every i}\}$.
    We first show that $\widetilde{\rho_G}$ is the only highest weight in the finite set $D_G$.
    Since each fundamental representation $\rho_j$ has highest weight $\widetilde{\omega}_j$, we see that
    \begin{align}
        \chi_j = [\widetilde{\omega}_j] +\text{terms of lower weight},
    \end{align}
    and consequently, choosing $b_1,\ldots,b_r$ to be dual to the fundamental weights, we see that
    \begin{align}
        \partial_{b_i} \chi_j = \delta_{ij} [\widetilde{\omega}_j] +\text{terms of lower weight}.
    \end{align}   
    Thus, we get that
    \begin{align}
        J_G &= \det(\partial_{b_i} \chi_j)_{1 \leq i,j \leq r} \\
        &=[\widetilde{\omega}_1\cdots\widetilde{\omega}_r] +\text{terms of lower weight} \\
        &=[\widetilde{\rho_G}] +\text{terms of lower weight}.
    \end{align}
    This shows that $\widetilde{\rho_G}$ is the unique highest weight in $D_G$.
    Now, this actually implies that $\widetilde{\rho_G}$ is the only element in $D_G$.
    Indeed, if there was some $\nu \in D_G$ with $\nu \neq \widetilde{\rho_G}$, then since $\nu$ is strictly $G$-dominant, we can write this $\nu$ as
    \begin{align}
        \dot{\nu} = \sum_{i=1}^{r} m_i \omega_i, \qquad m_i \in \Z_{\geq 1},
    \end{align}
    which contradicts the fact that $\widetilde{\rho_G}$ is the highest weight occurring in $\supp(J_G)$.
    Finally, since $a_{\widetilde{\rho_G}} = 1$, we see that
    \begin{align}
        J_G = \sum_{w \in \mathcal{W}_G} \det{(w)} [w(\widetilde{\rho_G})] = \Delta_G.
    \end{align} 
\end{ex}
\begin{ex}[The Lie Group case] \label{ex:Lie-group}
    Let $G$ be a compact, simply connected Lie group of rank $r$.
    Consider the symmetric presentation
    \[
        G\cong (G\times G)/\diag(G),
    \]
    with involution $\sigma(g,h)=(h,g)$.
    We choose $\mathcal I$ to consist of the fundamental representations of the first factor. Consequently, $\mathcal O$ consists of those coming from the second factor. Since these representations restrict to the fundamental representations of $\diag(G)$, the same calculation as in \cref{ex:equal-rank} gives
    \[
    J_{G\times G}=\Delta_G.
    \]
    Consequently, $J_{G\times G}/\Delta_G=1$, so \cref{const:Cartan-datum-on-G/K} gives
    \[
        W^0=\C_{\sgn},
        \qquad W^1=0,
    \]
    where $\C_{\sgn}$ denotes the one-dimensional representation of $\widehat K\cong G\times\{\pm1\}$ on which $G$ acts trivially and $z$ acts as $-1$.
    Thus the resulting Cartan datum consists of $\C_{\sgn}$ together with the fundamental representations of the second factor of $G\times G$.
\end{ex}

\subsection{Degree detection} \label{subsec:degree-detection}
The main goal of this section is to show that the Cartan datum given in \cref{const:Cartan-datum-on-G/K} is degree detecting.
\begin{prop} \label{prop:degree-detecting}
  The Cartan datum~$\mathbf{CD}_{G/K}$ (\cref{def:definition-of-our-Cartan-datum}) is degree detecting.
\end{prop}
The proof of \cref{prop:degree-detecting} is sketched at the beginning of \cref{subsec:construction-Cartan-datum} to motivate the definition of the Cartan datum on~$\slfrac{G}{K}$ in \cref{const:Cartan-datum-on-G/K}.
In this section, we carry this out precisely.
Namely, we first show that the map~$\Psi$ has non-zero degree (\cref{lem:Phi-non-zero-degree}).
Then, we compute an explicit formula for the image of $\cho(\rho_1) \smile \dots \smile\cho(\rho_r)$ along the map in \eqref{eq:map-cohomology-of-G-to-G/K} (\cref{lem:orientation-class-on-G/TK}).
Lastly, we complete the proof of \cref{prop:degree-detecting} by applying the Atiyah--Hodgkin theorem and doing some elementary calculations with characteristic classes.

\medbreak
The following Lemma is standard and can be found in various places in the literature.
However, we provide a proof for the convenience of the reader.
\begin{lem} \label{lem:Phi-non-zero-degree}
  The map~$\Psi\colon \slfrac{G}{T_K}\times T_K \to G$ has non-zero degree.
\end{lem}
\begin{proof}
    We will show that the map $\Psi$ has a regular point and that the sign of the Jacobian of $\Psi$ is constant on all regular points.
    Since $\Psi(gT_K, t) = g\Psi(eT_K, t)\sigma(g)^{-1}$, it suffices to consider $\mathd \Psi$ at points of the form $(eT_K, t)$.
    Recall the orthogonal decomposition $\mathfrak{g} = \mathfrak{k} \oplus \mathfrak{p}$, and write $\mathfrak{m} \coloneq \mathfrak{k} \cap \mathfrak{t}_K^{\perp}$.
    Hence, we can write $\mathfrak{g} = \mathfrak{m} \oplus \mathfrak{t}_K \oplus \mathfrak{p}$ and consequently make the standard identification $T_{(eT_K, t)}(G/T_K \times T_K) \cong \mathfrak{m} \oplus \mathfrak{p} \oplus \mathfrak{t}_K$.
    Take $Z \in \mathfrak{m} \oplus \mathfrak{p}$, $A \in \mathfrak{t}_K$, and compute that
    \begin{align}
        (\mathd L_{t^{-1}})_t \circ \mathd \Psi_{(eT_K,t)}(Z,A)
        &= \left.\frac{\mathd}{\mathd s}\right|_{s=0}
        t^{-1}\Psi\bigl(\exp(sZ)T_K,t\exp(sA)\bigr)\\
        &= \left.\frac{\mathd}{\mathd s}\right|_{s=0}
        t^{-1}\exp(sZ)t\exp(sA)\sigma(\exp(sZ))^{-1}\\
        &= \left.\frac{\mathd}{\mathd s}\right|_{s=0}
        \exp\bigl(s\Ad_{t^{-1}}Z\bigr)
        \exp(sA)\exp\bigl(-s\,\mathd \sigma_e(Z)\bigr)\\
        &= \Ad_{t^{-1}}Z+A-\mathd \sigma_e(Z).
    \end{align}
    Since $\mathfrak{m} \subset \ker(\mathd \sigma_e - 1)$, and $\mathfrak{p} \subset \ker(\mathd \sigma_e +1)$, and $\Ad_t$ preserves each summand, we see that we can write $(\mathd L_{t^{-1}})_t \circ \mathd \Psi_{(eT_K,t)} \colon \mathfrak{m} \oplus \mathfrak{p} \oplus \mathfrak{t}_K \to \mathfrak{m} \oplus \mathfrak{p} \oplus \mathfrak{t}_K$ as
    \[
    \begin{pmatrix}
        \left.(\Ad_{t^{-1}}-\id)\right|_{\mathfrak m} & 0 & 0\\
        0 & \left.(\Ad_{t^{-1}}+\id)\right|_{\mathfrak p} & 0\\
        0 & 0 & \id_{\mathfrak{t}_K}
    \end{pmatrix}, 
    \]
    and consequently we get that the corresponding Jacobian, as a function of $t$, can be written as $D(t)=\det_{\mathfrak m}(\Ad_{t^{-1}}-1)\det_{\mathfrak p}(\Ad_{t^{-1}}+1)$.
    Since $\Ad_{t^{-1}}\vert_{\mathfrak{m}} \in \SO(\mathfrak{m})$ and $\Ad_{t^{-1}}\vert_{\mathfrak{p}} \in \SO(\mathfrak{p})$, it follows that $D(t) \geq 0$.
    Now we show that there is a point $t \in T_K$ where $D(t) > 0$.
    Since $T_K$ is a maximal torus of $K$, we get that $\mathfrak{m} = \mathfrak{k} \cap \mathfrak{t}_K^{\perp}$ splits entirely according to its roots $\mathfrak{m} = \bigoplus_{\alpha \in \Phi_K^+} \mathfrak{m}_{\alpha}$.
    Consequently, for all $t \in T_K$ such that $\alpha(t) \neq 1$, we have that $\det_{\mathfrak{m}}(\Ad_{t^{-1}} - 1) > 0$.
    The set of such $t \in T_K$ forms a dense subset.
    Next, by continuity of the determinant we see that $\det_{\mathfrak p}(\Ad_{t^{-1}}+1)$ is strictly positive for all $t$ in a neighborhood of the identity of $T_K$.
    This finishes the proof.
\end{proof}
\begin{lem} \label{lem:orientation-class-on-G/TK}
  The following formula holds
  \begin{equation}
    \left\langle\Psi^*\bigl(\cho(\rho_1)\smile\cdots\smile\cho(\rho_r)\bigr),[T_K]\right\rangle 
    =\pm 2^q\, \mathcal \ch^{T_{\widehat{K}}}(J_G)\smile \pi^*\left(\prod_{j\in\mathcal O}\eta_{V_j}\right).
  \end{equation}
\end{lem}
\begin{proof}
Let $p_1 \colon G/T_K \times T_K \to G/T_K$ and $p_2 \colon G/T_K \times T_K \to T_K$ denote the projections onto the first and second factors, respectively.
Let $\lambda_1,\ldots,\lambda_s\in\Lambda_K$ be the basis dual to the chosen cocharacter basis $b_1,\ldots,b_s\in\Lambda_K^*$, and let  $\xi_\ell = \cho(\lambda_{\ell}) = \lambda_{\ell}^*u \in \HZ^1(T_K;\R)$, where $u \in \HZ^1(S^1; \R)$ is the image of the counterclockwise generator of $\HZ^1(S^1; \Z)$.
For every $j\in\{1,\ldots,r\}$, consider the gauge transformation
\[
    a_j(gT_K,t)\coloneq\rho_j(g)\rho_j(t)\rho_j(g)^{-1}
\]
of the trivial $V_j$ bundle over $G/T_K \times T_K$.
Since \(\Psi(gT_K,t)=gt\sigma(g)^{-1}\), we have \(\rho_j\circ\Psi=a_j(\rho_j\circ c\circ\pi\circ p_1)\).
By naturality and \eqref{eq:odd-chern-group-hom},
\[
\begin{aligned}
    \Psi^*\cho(\rho_j)
    &= \cho(a_j)+\cho(\rho_j\circ c\circ\pi\circ p_1) \\
    &= \cho(a_j)+p_1^*\pi^*c^*\cho(\rho_j) \\
    &= \cho(a_j)+p_1^*\pi^*\eta_{V_j}.
\end{aligned}
\]
Now, we want to compute $\cho(a_j)$.
To this end, let $V_j = \bigoplus_{\mu \in \mathrm{Wt}(\rho_j)} V_{j, \mu}$ be the weight decomposition of the fundamental representation $\rho_j \colon G \to \U(V_j)$ and consider the associated bundle $E_j : = G \times_{T_K} V_j \to G/T_K$.
Using the aforementioned weight decomposition, we can write $E_j \cong \bigoplus_{\mu} L_{\mu}^{\oplus \dim(V_{j, \mu})}$, where each $L_{\mu}$ is the complex line bundle associated to the weight $\mu$.
Note that since $\rho \colon T_K \to \U(V_j)$ extends to a representation of all of $G$, we get the induced trivialization
\begin{align}
    \Theta_j \colon E_j &\to G/T_K \times V_j \\
    {[g, v]} &\mapsto (gT_K, \rho_j(g)v),
\end{align}
and pulling this bundle isomorphism back along the projection $p_1$, we get the isomorphism
\begin{align}
    \widetilde{\Theta}_j \colon p_1^*(E_j) &\to G/T_K \times T_K \times V_j \\
    (gT_K, t, [g,v]) &\mapsto (gT_K, t, \rho_j(g)v).
\end{align}
This allows us to simplify the gauge transform $a_j$ by considering the conjugated gauge transformation $\widetilde{a}_j\coloneq\widetilde{\Theta}_j^{-1} \circ a_j \circ \widetilde{\Theta}_j$ on $p_1^*E_j$.
We compute for any point $(gT_K, t, [g,v]) \in p_1^*E_j$ that
\begin{align}
    \widetilde{\Theta}_j^{-1} \circ a_j \circ \widetilde{\Theta}_j
    (gT_K,t,[g,v])
    &=
    \widetilde{\Theta}_j^{-1}
    \bigl(gT_K,t,
    \rho_j(g)\rho_j(t)\rho_j(g)^{-1}\rho_j(g)v\bigr)
    \\
    &=
    \widetilde{\Theta}_j^{-1}
    \bigl(gT_K,t,\rho_j(g)\rho_j(t)v\bigr)
    \\
    &=
    \bigl(gT_K,t,[g,\rho_j(t)v]\bigr).
\end{align}
This means that the gauge transform $\widetilde{a}_j$ acts on each summand of the decomposition $p_1^*E_j \cong \bigoplus_{\mu} p_1^*(L_{\mu}^{\oplus \dim(V_{j, \mu})})$ as
\begin{align}
    \widetilde{a}_j(gT_K, t,[g, v]) &= (gT_K, t, [g, \rho_j(t)v]) = (gT_K, t, [g, \mu(t)v]) = p_2^*\mu (gT_K, t, [g, v]).
\end{align}
Hence, by property \eqref{eq:other-bundle}, we see that
\begin{align}\label{eq:the-essential-equation}
    \cho\!\left(p_1^*L_\mu^{\oplus m_{j,\mu}},p_2^*\mu\right) =  m_{j, \mu} p_1^*\ch(L_\mu)\smile p_2^*\cho(\mu) = m_{j, \mu} p_1^*\ch(L_\mu)\smile p_2^*\xi_\mu,
\end{align}
where we have used the notation that $m_{j, \mu} = \dim(V_{j, \mu})$ and $\xi_{\mu} = \cho(\mu)$.
This allows us to compute that
\begin{align}
    \cho(a_j)
    &= \cho(p_1^*E_j,\widetilde a_j) \\
    &= \sum_{\mu\in\mathrm{Wt}(\rho_j)}
       \cho\!\left(
           p_1^*L_\mu^{\oplus m_{j,\mu}},
           p_2^*\mu
       \right) \\
    &\overset{\mathclap{\raisebox{0ex}{$\scriptstyle\eqref{eq:the-essential-equation}$}}}{=}  \sum_{\mu\in\mathrm{Wt}(\rho_j)}
       m_{j,\mu}\,
       p_1^*\ch(L_\mu)\smile p_2^*\xi_\mu \\
    &= \sum_{\mu\in\mathrm{Wt}(\rho_j)}
       m_{j,\mu}\,
       p_1^*\ch^{T_{\widehat{K}}}([\mu])
       \smile
       p_2^*\left(
           \sum_{\ell=1}^s \mu(b_\ell)\xi_\ell
       \right) \\
    &= \sum_{\ell=1}^s
       p_1^*\ch^{T_{\widehat{K}}}\left(
           \sum_{\mu\in\mathrm{Wt}(\rho_j)}
           m_{j,\mu}\mu(b_\ell)[\mu]
       \right)
       \smile p_2^*\xi_\ell \\
    &= \sum_{\ell=1}^s
       p_1^*\ch^{T_{\widehat{K}}}\bigl(\partial_{b_\ell}\chi_j\bigr)
       \smile p_2^*\xi_\ell \\
    &=: A_j.
\end{align}
Writing \(B_j\coloneq p_1^*\pi^*\eta_{V_j}\), we thus have \(\Psi^*\cho(\rho_j)=A_j+B_j\).
To compute the product of these classes, we use the involution \(\tau\) introduced in \cref{subsec:presentation-G/K}.
Let
\[
    \mathcal{I}_0\coloneq\{a\in \mathcal{I}\mid \tau(a)=a\},
    \qquad
    \mathcal{I}_1\coloneq\{a\in \mathcal{I}\mid \tau(a)\neq a\}.
\]
Since \(\sigma|_{T_K}=\id\), we have \(\chi_{\tau(j)}=\chi_j\) and hence \(A_{\tau(j)}=A_j\).
Moreover, \(\sigma\circ c=\operatorname{inv}\circ c\), so \eqref{eq:odd-chern-group-hom} gives \(\eta_{V_{\tau(j)}}=-\eta_{V_j}\) and hence \(B_{\tau(j)}=-B_j\).
For \(j\in\mathcal I_0\), we therefore have \(\eta_{V_j}=0\) and \(\Psi^*\cho(\rho_j)=A_j\).

Since \(\tau\) maps \(\mathcal I_1\) bijectively onto \(\mathcal O\), we can group the remaining factors into pairs.
For each \(j\in\mathcal I_1\), the classes \(A_j\) and \(B_j\) have odd parity, so their squares vanish and they anticommute.
Thus
\[
\begin{aligned}
    \Psi^*\cho(\rho_j)\smile\Psi^*\cho(\rho_{\tau(j)})
    &= (A_j+B_j)\smile(A_j-B_j) \\
    &= -2A_j\smile B_j \\
    &= 2A_j\smile B_{\tau(j)}.
\end{aligned}
\]
Since \(\abs{\mathcal I_1}=\abs{\mathcal O}=q\), multiplying the contributions of all orbits gives
\[
    \Psi^*\left(\prod_{j=1}^r\cho(\rho_j)\right)
    =\pm 2^q
    \left(\prod_{j\in\mathcal I}A_j\right)
    \smile p_1^*\pi^*\left(\prod_{j\in\mathcal O}\eta_{V_j}\right),
\]
where the sign comes from reordering the factors.
It remains to compute the first factor.
Since $|\mathcal I|=s$ and the classes $p_1^*\ch^{T_{\widehat{K}}}(\partial_{b_\ell}\chi_j)$ have even degree and $p_2^*\xi_{\ell}$ each have odd degree, we obtain that
\begin{align}
    \prod_{j\in\mathcal I} A_j
    &=
    \prod_{j \in \mathcal{I}} \sum_{\ell=1}^s
       p_1^*\ch^{T_{\widehat{K}}}\bigl(\partial_{b_\ell}\chi_j\bigr)
       \smile p_2^*\xi_\ell
    \\&=
    p_1^*
    \det\left(
        \ch^{T_{\widehat{K}}}\bigl(\partial_{b_\ell}\chi_j\bigr)
    \right)_
    {\substack{j\in\mathcal I\\1\leq\ell\leq s}}
    \smile
    p_2^*(\xi_1\smile\cdots\smile\xi_s)
    \notag\\
    &=
    p_1^*\ch^{T_{\widehat{K}}}\left(
        \det\left(
            \partial_{b_\ell}\chi_j
        \right)_
        {\substack{j\in\mathcal I\\1\leq\ell\leq s}}
    \right)
    \smile
    p_2^*(\xi_1\smile\cdots\smile\xi_s)
    \notag\\
    &=
    p_1^*\ch^{T_{\widehat{K}}}(J_G)
    \smile
    p_2^*(\xi_1\smile\cdots\smile\xi_s).
\end{align}
Consequently, we obtain the formula
\begin{align}
    &\Psi^*\bigl(
        \cho(\rho_1)\smile\cdots\smile\cho(\rho_r)
    \bigr) \notag\\
    &\qquad =
    \pm 2^q\,
    p_1^*\ch^{T_{\widehat{K}}}(J_G)
    \smile
    p_2^*(\xi_1\smile\cdots\smile\xi_s)
    \smile
    p_1^*\pi^*\left(
        \prod_{j\in\mathcal O}\eta_{V_j}
    \right)
    \notag\\
    &\qquad =
    \pm 2^q\,
    p_1^*\left(
        \ch^{T_{\widehat{K}}}(J_G)
        \smile
        \pi^*\left(
            \prod_{j\in\mathcal O}\eta_{V_j}
        \right)
    \right)
    \smile
    p_2^*(\xi_1\smile\cdots\smile\xi_s),
\end{align}
and so by integrating over the $T_K$-factor we get that
\begin{align}
    \left\langle
        \Psi^*\bigl(
            \cho(\rho_1)\smile\cdots\smile\cho(\rho_r)
        \bigr),
        [T_K]
    \right\rangle
    &=
    \pm 2^q\,
    \ch^{T_{\widehat{K}}}(J_G)
    \smile
    \pi^*\left(
        \prod_{j\in\mathcal O}\eta_{V_j}
    \right),
\end{align}
which finishes the proof.
\end{proof}

\begin{lem}\label{lem:fundamental-characters-orientation}
  Let \(G\) be a compact simply connected Lie group of rank \(r\) with fundamental representations \(\rho_1,\ldots,\rho_r\).
  For some \(C\in\R \setminus \{0\}\), its orientation class \([G]^*\in\HZ^{\dim G}(G;\R)\) satisfies
  \[
    [G]^* = C\,\cho(\rho_1)\smile\cdots\smile\cho(\rho_r).
  \]
\end{lem}
\begin{proof}
  The Atiyah--Hodgkin Theorem \cite{Atiyah-K-theory-Lie-grps, Hodgkin-K-theory-Lie-grps} states that
  \begin{equation}
      \K^*(G)\cong\Lambda_{\Z}(\rho_{1},\ldots,\rho_{r}), \qquad \mathrm{deg}(\rho_i) = 1.
  \end{equation}
  Consequently, the product $\rho_1 \dots \rho_r$ spans the top degree of the exterior algebra $\Lambda_{\Z}(\rho_{1},\ldots,\rho_{r})$.
  Since the Chern character becomes an isomorphism after tensoring with \(\R\),
  \begin{equation}
      \ch \colon \K^*(G) \otimes \R \cong \Lambda_{\R}(\rho_{1},\ldots,\rho_{r}) \to \HZ^*(G;\R),
  \end{equation}
  it preserves the top exterior power. Indeed, the top exterior power is the highest non-zero power of the unique maximal ideal; hence, it is preserved by ring isomorphisms. Therefore, there is a non-zero $C \in \R$ such that
  \begin{align}
    \sqbrackets{G}^*&=C\, \cho(\rho_{1}) \smile \dots \smile\cho(\rho_{r}). \qedhere
  \end{align}
\end{proof}

\begin{lem}\label{lem:vertical-euler-class}
  For the projection \(\pi\colon G/T_K\to G/K\), the \(\Ahat\)-class and the Euler class of the vertical tangent bundle \(T_\pi\) satisfy
  \[
    \Ahat(T_\pi)\smile\ch^{T_{\widehat{K}}}(\Delta_K)=\EulerClass(T_\pi)
    \qquad\text{in }\HZ^*(G/T_K;\R).
  \]
\end{lem}
\begin{proof}
  Since 
  \[
    T_{\pi} = G \times_K (K \times_{T_K} \mathfrak{k}/\mathfrak{t}_K) = G\times_{T_K} (\mathfrak{k}/\mathfrak{t}_K),
  \]
  we see that $\EulerClass(T_\pi)=\prod_{\alpha\in\Phi_K^+}c_1(L_\alpha)$.
  Similarly, we have that
  \begin{align}
      \Ahat(T_{\pi}) = \prod_{\alpha \in \Phi_K^+} \frac{c_1(L_{\alpha})}{\eu^{c_1(L_{\alpha})/2} - \eu^{-c_1(L_{\alpha})/2}}.
  \end{align}
  Because $\ch^{T_{\widehat{K}}}(\Delta_K) =\prod_{\alpha\in\Phi_K^+}\bigl(\eu^{c_1(L_\alpha)/2}-\eu^{-c_1(L_\alpha)/2}\bigr)$, the identity follows by multiplication.
\end{proof}

\begin{proof}[Proof of \cref{prop:degree-detecting}]
  By \cref{lem:fundamental-characters-orientation,lem:orientation-class-on-G/TK}, we see that
  \begin{align}\label{eq:orientation-equals-expr-lemma}
      (\Psi^*[G]^*)/[T_K] = \widetilde{C}\,\ch^{T_{\widehat{K}}}(J_G)\smile
    \pi^*\bigl (
        \prod_{j\in\mathcal O}\eta_{V_j}
    \bigr ),
  \end{align}
  where $\widetilde{C} = \pm 2^qC \neq 0$.
  Now, we wish to simplify $\ch^{T_{\widehat{K}}}(J_G)$ further.
  By \cref{lem:vertical-euler-class}, we obtain that
  \begin{align}\label{eq:usual-thing}
  \begin{split}
      \Ahat(T_\pi)\smile\ch^{T_{\widehat{K}}}(J_G)&= \Ahat(T_\pi)\smile \ch^{T_{\widehat{K}}}(\Delta_K) \smile \ch^{T_{\widehat{K}}}(J_G/\Delta_K) \\
      &=\EulerClass(T_\pi) \smile \ch^{T_{\widehat{K}}}(J_G/\Delta_K).
  \end{split}
  \end{align}
  Since $\ch^{T_{\widehat{K}}}(J_G) \smile\pi^*\bigl (\prod_{j\in\mathcal O}\eta_{V_j}\bigr )$ is a top degree cohomology class, multiplying it by the class $\Ahat(T_{\pi})$ does not change the cohomology class.
  Hence, we can compute that
    \begin{align}\label{eq:combining-usual-thing-w-orietation-class}
    \begin{split}
      (\Psi^*[G]^*)/[T_K] & \overset{\mathclap{\raisebox{1ex}{$\scriptstyle\eqref{eq:orientation-equals-expr-lemma}$}}}{=}\widetilde{C}\,\ch^{T_{\widehat{K}}}(J_G)\smile \pi^*\bigl (\prod_{j\in\mathcal O}\eta_{V_j}\bigr ) \\
      &= \widetilde{C} \, \Ahat(T_\pi) \smile \ch^{T_{\widehat{K}}}(J_G)\smile \pi^*\bigl (\prod_{j\in\mathcal O}\eta_{V_j}\bigr ) \\
      &\overset{\mathclap{\raisebox{1ex}{$\scriptstyle\eqref{eq:usual-thing}$}}}{=}\widetilde{C} \, \EulerClass(T_\pi)\smile \ch^{T_{\widehat{K}}}(J_G/\Delta_K) \smile \pi^*\bigl (\prod_{j\in\mathcal O}\eta_{V_j}\bigr ).
    \end{split}
  \end{align}
  And since $\pi_!(\EulerClass(T_\pi)) = \chi(K/T_K) = \abs{\mathcal{W}_K}$ by \cref{prop:flag-euler-characteristic}, this means that we finally get that
  \begin{equation} \label{eq:proof-degree-detecting}
    \begin{split}
      \deg\brackets{\Psi} \sqbrackets{X}^*
      &\overset{\mathclap{\raisebox{1ex}{$\scriptstyle\eqref{eq:map-cohomology-of-G-to-G/K}$}}}{=}\pi_!\bigl((\Psi^*[G]^*)/[T_K]\bigr) \\
      &\overset{\mathclap{\raisebox{1ex}{$\scriptstyle\eqref{eq:combining-usual-thing-w-orietation-class}$}}}{=} \widetilde{C}\pi_!\Bigl(\EulerClass(T_\pi)\smile \ch^{T_{\widehat{K}}}(J_G/\Delta_K) \smile  \pi^*\bigl (\prod_{j\in\mathcal O}\eta_{V_j}\bigr )\Bigr) \\
      &\overset{\mathclap{\raisebox{1ex}{$\scriptstyle\eqref{eq:correct-chern-character}$}}}{=}\widetilde{C}\pi_!\Bigl(\EulerClass(T_\pi)\smile \pi^*\grch^{\widehat{K}}(W) \smile  \pi^*\bigl (\prod_{j\in\mathcal O}\eta_{V_j}\bigr )\Bigr) \\
      &=\widetilde{C}\,\chi(K/T_K) \grch^{\widehat{K}}(W) \smile \prod_{j\in\mathcal O}\eta_{V_j} \\
      &= \widetilde{C}\, \abs{\mathcal{W}_K} \grch^{\widehat{K}}(W) \smile \prod_{j\in\mathcal O}\eta_{V_j},
    \end{split}
  \end{equation}
  and since $\deg(\Psi) \neq 0$, we may complete the proof.
\end{proof}

\begin{rem}
    The above computational trick of multiplying the Chern character by the $\Ahat$-class also appears in the classical scalar curvature rigidity argument of Goette and Semmelmann~\cite[proof of Theorem~2.4]{Goette2000}, where one uses the standard fact that
    \[
        \ch(\Sigma^+TX-\Sigma^-TX) = \Ahat(TX)\smile\ch(\Sigma^+TX-\Sigma^-TX)
        = \EulerClass(TX).
    \]
    Here, the first equality holds since the graded Chern character of the spinor module is concentrated in top degree. In our argument, we apply the analogous identity to the vertical tangent bundle of the projection $\pi\colon G/T_K\to G/K$, thereby recovering the Euler characteristic of the fiber $K/T_K$ rather than that of $X$ itself.
\end{rem}

\subsection{Scalar curvature detection} \label{subsec:scalar-curv-detecting}
In this section we show that the Cartan datum $\mathbf{CD}_{G/K}$ constructed in \cref{subsec:construction-Cartan-datum} for the presentation $\slfrac{G}{K}$ of the symmetric space~$X$ given in \cref{subsec:presentation-G/K} is scalar curvature detecting.
This is the final step of the proof of \cref{thm:existence-detecting-Cartan-datum}.
We adopt the notation of the previous sections, meaning that the set of weights of a representation $\rho \colon K \to \U(V)$ will be denoted by $\Wt(\rho) \subset \Lambda_K$ and the corresponding set of infinitesimal weights will be denoted by $\iWt(\rho) \subset \mathfrak{t}_K^*$.
However, to avoid having to say "infinitesimal" all the time, we shall simply also say weights to refer to elements of $\iWt(\rho)$.
\medbreak
\begin{prop} \label{prop:scalar-curvature-detecting}
  The Cartan datum $\mathbf{CD}_{G/K}$ (\cref{def:definition-of-our-Cartan-datum}) is scalar curvature detecting.
\end{prop}
Let $\mathbf{CD}_{G/K} =\brackets{W;\set{V_j}_{j\in \mathcal O}}$ be the Cartan datum on $X=\slfrac{G}{K}$ from \cref{const:Cartan-datum-on-G/K}, and let
\begin{equation}
  F_{\full}\coloneqq W\otimes \bigotimes_{j\in \mathcal O} \restrict{V_j}{K}, \quad \text{and} \quad
  \rho_{\full}\colon \widehat{K} \To{} U\brackets{F_{\full}}
\end{equation}
be the full coefficient module and its associated $\widehat{K}$-representation, respectively.
We denote by
\begin{equation} 
  \rho_{\Sigma_{\mathfrak g}}\colon G \To{} U\brackets{\Sigma_{\mathfrak g}}, \quad
  \rho_{\Sigma_{\mathfrak k}}\colon \widehat{K} \To{} U\brackets{\Sigma_{\mathfrak k}} \quad  \text{and} \quad 
  \rho_{\Sigma_{\mathfrak p}}\colon \widehat{K} \To{} U\brackets{\Sigma_{\mathfrak p}}
\end{equation} 
the precompositions of the complex spin representations of $\Spin\brackets{\mathfrak g}$, $\Spin\brackets{\mathfrak k}$, and $\Spin\brackets{\mathfrak p}$ along the lifted adjoint homomorphisms $\widetilde{\Ad}_G \colon G \to\Spin\brackets{\mathfrak g}$ and $\widehat{K}\to\Spin\brackets{\mathfrak k}$ (see the proof of \cref{lem:Reps-giving-W-well-defined}) and the canonical projection $\widehat{K}\to\Spin\brackets{\mathfrak p}$, respectively.
Since $\mathfrak{g} = \mathfrak{k} \oplus \mathfrak{p}$ and $\Ad_G\vert_{K} = \Ad_K \oplus \iota $, we get, as ungraded $\widehat{K}$-modules, that
\begin{align}\label{eq:split-spin-rep}
    \rho_{\Sigma_{\mathfrak g}} \vert_{\widehat{K}} \cong (\rho_{\Sigma_{\mathfrak k}} \otimes \rho_{\Sigma_{\mathfrak p}})^{\oplus m},
\end{align}
where $m = 2$ if both $\dim{\mathfrak{k}}$ and $\dim{\mathfrak{p}}$ are odd, and $m= 1$ otherwise.
\medbreak
In the remainder of this section we give a proof of \cref{prop:scalar-curvature-detecting}.
We have to show that the Cartan datum is scalar curvature detecting in the sense of \cref{def:degree-scalar-curvature-detecting}, i.e.\ the metric Casimir of the full coefficient module~$F_{\full}$ satisfies
\begin{equation} \label{eq:have-to-show-scalar-curv-detecting}
  C^{F_{\full}}\leq \frac{\scal_X}{8} \id_{F_{\full}}.
\end{equation}
The proof splits into three steps.
We first compare the set of weights of the representation~$\rho_{\full}$ to the set of weights of the spin representation (see \cref{lem:conv_contained_in_spin_rep}).
Here, the concrete form of the $\widehat{K}$-module $F_{\full}$ given in \cref{const:Cartan-datum-on-G/K} plays a crucial role.
Then, in the second step, we relate the spin representation to the scalar curvature of the manifold~$X$ (\cref{lem:estimate-spin-rep}).
In the last step, we combine the first two steps and show the estimate in \eqref{eq:have-to-show-scalar-curv-detecting} for the full metric Casimir of~$F_{\full}$.
\medbreak
As a main ingredient, we use that the Casimir of an irreducible $\widehat{K}$-representation $\rho\colon \widehat{K} \to U\brackets{F}$ is given by
\begin{equation} \label{eq:highest-weight-formula}
  C^F=\scalarproduct{\lambda}{\lambda+2\rho_K} \id_{F}, 
\end{equation}
where~$\lambda$ is the highest weight of~$\rho$.

\begin{lem} \label{lem:conv_contained_in_spin_rep}
   The $\widehat K$-representation~$\rho_{\full}$ satisfies
   \begin{equation}
    \iWt\brackets{\rho_{\full}} \subseteq \conv\iWt \brackets{\rho_{\Sigma_{\mathfrak p}}}.
   \end{equation}
  Here~$\conv$ denotes the convex hull in $\mathfrak t_K^*$.
\end{lem}

\begin{proof}
    Recall from \cref{const:Cartan-datum-on-G/K} that the full $\widehat{K}$ module of the Cartan datum $\mathbf{CD}_{G/K}$ is
  \begin{equation}
    \rho_\full\colon \widehat{K} \To{} U\brackets[\big]{F^\full}, \qquad 
    F^\full=\brackets[\Bigg]{\bigoplus_{\nu \in D :\,a_{\nu} \neq 0} (V^{\lambda_{\nu}})^{\oplus\abs{m_\nu}}}\otimes \bigotimes_{j\in \mathcal O} \restrict{V_j}{K}.
  \end{equation}
  Here, $V_j$ is the $G$-module associated to the fundamental representation~$\rho_j$ given in \eqref{eq:fundamental-representations}, $J_G$ and $a_{\nu}$ are as in \eqref{eq:JG_and_m_nu}, $D\subseteq \supp\brackets{J_G}\subseteq \Lambda_K$ is as in \cref{const:Cartan-datum-on-G/K}, and $\rho_{\lambda_\nu}\colon \widehat{K}\to U\brackets{V^{\lambda_{\nu}}}$ is the irreducible representation with highest weight $\lambda_\nu=\dot{\nu}-\rho_K \in \mathfrak{t}_K^*$.\medbreak

\medbreak

     \textbf{Claim.}
    Let $H\in \mathfrak t_K$ be $K$-dominant, and $w \in \mathcal{W}_G$ be such that $w H\in \mathfrak t_G$ is $G$-dominant.
    Let $\theta \in \iWt\brackets{\rho_{\lambda_\nu}}$ for some $\nu\in D$ and let $\theta_j\in \iWt\brackets{\restrict{\rho_j}{K}}$ for $j \in \mathcal{O}$.
    Then we have that
    \begin{enumerate}
      \item \label{align:proof-to-show-part2}
        $\theta_j\brackets{H}\leq \omega_j\brackets{w H}\quad\text{for all }j\in\mathcal O$.
      \item \label{align:proof-to-show-part1}
        $\theta\brackets{H}\leq \sum_{j\in\mathcal I}\omega_j\brackets{w H}-\rho_K\brackets{H}$.
      \item \label{align:proof-to-show-part3}
        $\max_{\lambda\in\iWt\brackets{\rho_{\Sigma_{\mathfrak{p}}}}}\lambda\brackets{H}=\sum_{j=1}^{r}\omega_j\brackets{w H}-\rho_K\brackets{H}$.
    \end{enumerate} \medbreak
    Now, assuming the three claims for the moment, we prove the lemma.
    Fix arbitrary $\mu\in\iWt\brackets{\rho_\full}$ and $H\in\mathfrak t_K$, and decompose~$\mu$ as
    \begin{equation} \label{eq:mu-expression}
      \mu=\theta+\sum_{j\in \mathcal O} \theta_j \in \iWt\brackets{\rho_\full}.
    \end{equation}
     Choose $u\in\mathcal{W}_K$ such that $uH\in \mathfrak t_K$ is $K$-dominant and $w\in \mathcal{W}_G$ such that $w uH\in \mathfrak t_G$ is $G$-dominant.
     Then, by the three parts of the previous claim together with Weyl invariance, we obtain that
    \begin{equation}
      \begin{split}
        \mu\brackets{H}
        =\brackets{u \mu}\brackets{uH}
        =\brackets{u\theta}\brackets{uH}+\sum_{j\in \mathcal O} \brackets{u\theta_j}\brackets{uH}
        &\leq \sum_{j\in \mathcal I \sqcup \mathcal O} \omega_j\brackets{w uH}-\rho_K\brackets{uH} \\
        &=\max_{\lambda\in \iWt\brackets{\rho_{\Sigma_{\mathfrak{p}}}}}\lambda\brackets{uH}
        =\max_{\lambda\in \iWt\brackets{\rho_{\Sigma_{\mathfrak{p}}}}}\lambda\brackets{H}.
      \end{split}
    \end{equation}
    Since this inequality holds for every $H\in\mathfrak t_K$, it follows that $\mu\in\conv\iWt\brackets{\rho_{\Sigma_{\mathfrak{p}}}}$. Thus it remains to prove parts \labelcref{align:proof-to-show-part2}--\labelcref{align:proof-to-show-part3} of the previous claim.
    \medbreak \textbf{Proof of claim~\labelcref{align:proof-to-show-part2}.}
      Fix $j\in\mathcal O$ and choose $\overline{\theta}_j\in\iWt\brackets{\rho_j}$ such that $\restrict{\overline{\theta}_j}{\mathfrak t_K}=\theta_j$.
      Then we obtain by Weyl invariance
      \begin{equation}
        \theta_j\brackets{H}
        =\overline{\theta}_j\brackets{H}
        =\brackets{w \overline{\theta}_j}\brackets{w H}
        \leq \omega_j\brackets{w H}.
      \end{equation}
      In the last step we used that $w H\in \mathfrak t_G$ is $G$-dominant and that $\omega_j$ is the highest weight of~$V_j$.
    \medbreak \textbf{Proof of claim~\labelcref{align:proof-to-show-part1}.}
      Since~$\lambda_\nu$ is the highest weight of~$V^{\lambda_\nu}$ and $\theta\in \iWt\brackets{\rho_{\lambda_\nu}}$, we obtain by $K$-dominance of~$H$ that
      \begin{equation} \label{eq:proof-beginning-lemma-scalar-curvature-detecting}
        \theta\brackets{H}\leq \lambda_\nu\brackets{H}\overset{\text{def.}}{=}\dot{\nu}\brackets{H}-\rho_K\brackets{H}.
      \end{equation}
      It remains to estimate $\dot{\nu}\brackets{H}$.
      Note that
      \begin{equation}
        \nu\in D\subseteq \supp\brackets{J_G}\subseteq \sum_{j\in \mathcal I} \Wt\brackets{\restrict{\rho_j}{K}},
      \end{equation}
      where the sum of weight sets is understood as the Minkowski sum.
      Here the second inclusion holds by the determinant definition of~$J_G$ in \eqref{eq:def-JG-DeltaK}, since differentiation introduces no new exponents and each product in the determinant expansion contains one factor from every row indexed by~$\mathcal I$.
      It follows that
      \begin{equation}
        \dot{\nu}\brackets{H}
        \leq \sum_{j\in \mathcal I}\,\max_{\mu\in \iWt\brackets{\restrict{\rho_j}{K}}} \mu\brackets{H}
        = \sum_{j\in \mathcal I}\, \max_{\eta\in \iWt\brackets{\rho_j}} \eta\brackets{H}
        = \sum_{j\in \mathcal I}\, \max_{\eta\in \iWt\brackets{\rho_j}} \eta\brackets{w H}
        = \sum_{j\in \mathcal I} \omega_j\brackets{w H},
      \end{equation}
      which proves together with \eqref{eq:proof-beginning-lemma-scalar-curvature-detecting} the estimate in~\labelcref{align:proof-to-show-part1}.
      In the second step we used $\iWt\brackets{\restrict{\rho_j}{K}}=\set{\restrict{\eta}{\mathfrak t_K}\in \mathfrak t_K^*\given \eta\in \iWt\brackets{\rho_j}}$. The third step holds by Weyl invariance, and in the last step we used that~$\omega_j$ is the highest weight of~$V_j$ and that $w H$ is $G$-dominant.
    \medbreak \textbf{Proof of claim~\labelcref{align:proof-to-show-part3}.}
      By \eqref{eq:split-spin-rep}, we get that
      \begin{equation} \label{eq:proof-beginning-lemma-scalar-curvature-detecting2}
        \max_{\lambda\in \iWt\brackets{\rho_{\Sigma_{\mathfrak g}}}} \lambda\brackets{H}
        =\max_{\lambda\in \iWt\brackets{\rho_{\Sigma_{\mathfrak k}}}} \lambda\brackets{H}
        +\max_{\lambda\in \iWt\brackets{\rho_{\Sigma_{\mathfrak p}}}} \lambda\brackets{H}.
      \end{equation}
      Since~$w H\in \mathfrak t_G$ is $G$-dominant and $H\in \mathfrak t_K$ is $K$-dominant, we obtain by Weyl invariance that
      \begin{equation}
        \begin{split}
          &\max_{\lambda\in \iWt\brackets{\rho_{\Sigma_{\mathfrak g}}}} \lambda\brackets{H}
          =\max_{\lambda\in \iWt\brackets{\rho_{\Sigma_{\mathfrak g}}}} \lambda\brackets{w H}
          =\rho_G\brackets{w H}
          =\sum_{j=1}^r \omega_j\brackets{w H}, \quad \text{and} \\
          &\max_{\lambda\in \iWt\brackets{\rho_{\Sigma_{\mathfrak k}}}} \lambda\brackets{H}=\rho_K\brackets{H},
        \end{split}
      \end{equation}
      and part~\labelcref{align:proof-to-show-part3} follows together with \eqref{eq:proof-beginning-lemma-scalar-curvature-detecting2}.
\end{proof}

\begin{lem} \label{lem:estimate-spin-rep}
    For all $\lambda$ in the convex hull of $\iWt \brackets{\rho_{\Sigma_{\mathfrak p}}}\subset \mathfrak t_K^*$, we have that
  \begin{equation}\label{eq:ineq-on-convex}
    \scalarproduct{\lambda}{\lambda+2\rho_K}\leq \frac{\scal_X}{8}.
  \end{equation}
\end{lem}
\begin{proof}
    Note that the function
  \begin{equation} 
    q\colon \mathfrak t_K^* \To{} \R, \quad \mu \Mapsto \scalarproduct{\mu}{\mu+2\rho_K}=\norm{\mu+\rho_K}^2-\norm{\rho_K}^2,
  \end{equation}
  which we want to bound on the convex hull of $\iWt(\rho_{\Sigma_{\mathfrak{p}}})$, is convex.
  Hence, to prove the lemma, it suffices to prove inequality \eqref{eq:ineq-on-convex} for every $\lambda \in \iWt(\rho_{\Sigma_{\mathfrak{p}}})$.
  To this end, first recall that the infinitesimal spin representation~$\rho_{\Sigma_{\mathfrak p},*}\colon \mathfrak k\to \mathfrak u\brackets{\Sigma_{\mathfrak p}}$ is given by
  \begin{equation}
    \rho_{\Sigma_{\mathfrak p},*}\brackets{z}=\tfrac{1}{2}\sum_{i<j}\scalarproduct{z}{\sqbrackets{e_i,e_j}}c\brackets{e_i}c\brackets{e_j}
  \end{equation}
  for all $z\in \mathfrak k$.
  Here $e_1,\dots,e_n$ form an orthonormal basis of $\mathfrak p$.
  The same calculation as in Claim~(2) in the proof of \cref{prop:curvature-term-Lichnerowicz-formula} \cite[cf.][Chapter~II, proof of Theorem~8.8]{Lawson1989} gives
  \begin{equation} \label{eq:metric-Casimir-spin-representation}
    C^{\Sigma_{\mathfrak p}}
    =-\sum_{\alpha=1}^{\dim\brackets{K}} \rho_{\Sigma_{\mathfrak p},*}\brackets{z_\alpha}^2
    =\frac{\scal_X}{8} \id_{\Sigma_{\mathfrak p}},
  \end{equation}
  where $\set{z_1,\dots,z_{\dim\brackets{K}}}$ is an orthonormal basis of $\mathfrak k$ as in the definition of the metric Casimir in \eqref{eq:def-metric-Casimir}.
  Let $\rho_{A} \colon \widehat{K} \to \U(A)$ be an irreducible sub-representation of $\rho_{\Sigma_{\mathfrak{p}}}$ with highest weight $\xi$.
  Since $C^{\Sigma_{\mathfrak{p}}}$ acts by a constant \eqref{eq:metric-Casimir-spin-representation}, we have that $C^{A}$ must act by the same constant, and so by \eqref{eq:highest-weight-formula}, we see that
  \begin{align}
      q(\xi) = \scalarproduct{\xi}{\xi + 2\rho_K} = \frac{\scal_X}{8}.
  \end{align}
  Now, for every $\mu \in \iWt(\rho_A)$, we have that $\norm{\mu}^2\leq\norm{\xi}^2$, and since $\xi-\mu$ is a nonnegative sum of positive roots, we have by dominance of~$\rho_K$ that $\scalarproduct{\mu}{\rho_K}\leq\scalarproduct{\xi}{\rho_K}$.
  Hence, for all $\mu \in \iWt(\rho_A)$, we see that
  \begin{align}
      q(\mu) \leq q(\xi) = \frac{\scal_X}{8},
  \end{align}
  which proves the lemma.
\end{proof}

\begin{proof}[Proof of \cref{prop:scalar-curvature-detecting}]
  Let $F\subseteq F_{\full}$ be an irreducible $\widehat{K}$-module, and denote its highest weight by~$\lambda$.
  By \cref{lem:conv_contained_in_spin_rep}, we have that $\lambda\in \iWt\brackets{F}\subseteq \iWt\brackets{F_{\full}}\subseteq \conv\brackets{\iWt\brackets{\rho_{\Sigma_{\mathfrak{p}}}}}$, and so by the highest weight formula \eqref{eq:highest-weight-formula}, together with \cref{lem:estimate-spin-rep}, we get that
  \begin{equation} \label{eq:end-proof-scalar-curv-detecting}
    C^F = \scalarproduct{\lambda}{\lambda+2\rho_K} \id_F 
    \leq \frac{\scal_X}{8} \id_F. 
  \end{equation}
   Since $F_{\full}$ decomposes into an orthogonal direct sum of irreducible modules and the Casimir preserves this decomposition, the same estimate holds on $F_{\full}$.
   Hence the Cartan datum is scalar curvature detecting and \cref{prop:scalar-curvature-detecting} is proved.
\end{proof}
Now, combining \cref{prop:degree-detecting} with \cref{prop:scalar-curvature-detecting} finishes the proof of \cref{thm:existence-detecting-Cartan-datum}.

\section{Proof of the main theorem} \label{sec:proof-main-theorem}
In this section, we give a complete proof of \cref{mainthm}. The idea is that for any compact connected symmetric space $N$, there exists a finite Riemannian covering $T \times X \to N$, where $T$ is a flat torus and $X$ is a compact simply-connected symmetric space. In \cref{lem:covering}, we note that proving the Theorem for $N$ is equivalent to proving it for $T \times X$.

To be precise, we say that \cref{mainthm} holds for a manifold $N$ if the conclusion of \cref{mainthm} holds for every map into $N$ satisfying the hypotheses of \cref{mainthm}.
\begin{lem}\label{lem:covering}
Let $N$ be a closed manifold and let $\pi\colon \widehat N\to N$ be a connected finite Riemannian covering.
Then \cref{mainthm} holds for $N$ if and only if it holds for $\widehat{N}$.
\end{lem}

\begin{proof}
First, suppose that \cref{mainthm} holds for $\widehat{N}$.
Let $f\colon M\to N$ satisfy the hypotheses of Theorem~A. Choose a connected component $\widehat M$ of the pullback $M\times_N\widehat N$.
The projection gives a finite covering $p\colon\widehat M\to M$ and a map $\widehat f\colon\widehat M\to\widehat N$ satisfying $\pi\circ\widehat f=f\circ p$.
Equip $\widehat M$ with the metric $p^*g_M$.
Since $T\widehat M\cong p^*TM$ and $\widehat f^*T\widehat N\cong p^*f^*TN$, we compute for $i \in \{1,2\}$ that $\widehat{f}^*w_i(T\widehat{N}) = p^*f^*w_i(TN) = p^*w_i(TM) = w_i(T\widehat M)$, and so we conclude that $\widehat{f}$ is spin.
Moreover, by choosing compatible isomorphisms between the relevant local orientation systems, we have that $\deg(\pi)\deg(\widehat f)=\deg(f)\deg(p)$, and so $\widehat f$ has nonzero degree.
Since $p$ and $\pi$ are local isometries, the metric and scalar curvature inequalities in Theorem~A pull back to $\widehat f$.
The extremality conclusion for $\widehat f$ therefore gives
\[
    \scal_M\circ p
    = \scal_{\widehat M}
    = \scal_{\widehat N}\circ\widehat f
    = \scal_N\circ f\circ p.
\]
As $p$ is surjective, it follows that $\scal_M=\scal_N\circ f$.
\medbreak
Suppose now that the additional rigidity hypotheses of Theorem~A hold for $f$.
Positive Ricci curvature pulls back under $\pi$.
If $f$ is $1$-Lipschitz, then so is $\widehat{f}$ because $p$ and $\pi$ are local isometries.
Thus the rigidity conclusion for $\widehat f$ implies that $\widehat f$ is a local isometry.
The identity $\pi\circ\widehat f=f\circ p$ then implies that $f$ is a local isometry.
Since $M$ is closed and $N$ is connected, $f$ is a Riemannian covering.
Hence, \cref{mainthm} also holds for $N$.
The converse implication follows immediately by post-composing any map $f \colon M \to \widehat{N}$ with the covering $\pi$.
\end{proof}

The only remaining ingredient for proving \cref{mainthm} is to find a degree- and scalar curvature detecting Cartan datum on any flat torus, which is the content of the following lemma.

\begin{lem}\label{lem:flat-torus}
  There exists a degree- and scalar curvature detecting Cartan datum on any flat torus.
\end{lem}

\begin{proof}
Let $T= \R^k/\Lambda$ be any flat torus.
Let $G = T\times T$, and let $\sigma \colon G \to G$ be the involution given by $\sigma(a,b)=(b,a)$.
We see that $K\coloneq G^{\sigma} = \diag(T) \subset G$, and so by equipping $G$ with two times the product metric, we get an isometry $T \cong G/K$.
Since $T$ is abelian, the isotropy representation is trivial, so $\widehat K=K\times\{1,z\}$.
Let $\rho \colon \widehat{K} \to \U(\C)$ be the one-dimensional $\widehat{K}$-representation on which $K$ acts trivially and $z$ acts as $-1$, equipped with the trivial grading.
\medbreak
Equip $T$ with a character basis, and for $j \in \{1, \hdots, k\} =: \mathcal{O}$, let $V_j$ be the one-dimensional $T\times T$-module induced by the weight $(a,b)\mapsto p_j(ab^{-1})$, where $p_j \colon T \to S^1$ is the projection onto the $j$th coordinate.
Hence, $\mathbf{CD}_{T} = (\C; \{V_j\}_{j \in \mathcal{O}})$ defines a Cartan datum on $T$.
Since $K$ acts trivially on $\C$ and on each $V_j$, the full metric Casimir of $\mathbf{CD}_{T}$ vanishes.
Hence, the Cartan datum $\mathbf{CD}_{T}$ is scalar-curvature-detecting.
\medbreak
The graded Chern character of $\rho \colon \widehat{K} \to \U(\C)$ is clearly $1$.
The Cartan embedding is $c(t)=(t,t^{-1})$, so the gauge transformation associated to $V_j$ is $t\mapsto p_j(t)^2$.
The odd Chern character of the squaring map on $S^1$ is two times the class $u\in\HZ^1(S^1;\R)$, the image of the counterclockwise generator of $\HZ^1(S^1;\Z)$.
Hence, we see that
\begin{align}
    \prod_{j\in \mathcal{O}} \eta_{V_j} = 2^k p_1^*u \smile \hdots \smile p_k^*u,
\end{align}
and so the Cartan datum $\mathbf{CD}_{T}$ is degree detecting, which finishes the proof.
\end{proof}

\begin{proof}[Proof of \cref{mainthm}]
There exists a finite Riemannian covering $T\times X\to N$, where $T$ is a flat torus and $X$ is a compact simply-connected Riemannian symmetric space.
By \cref{lem:flat-torus} and \cref{thm:existence-detecting-Cartan-datum}, both factors admit degree- and scalar-curvature-detecting Cartan data, and hence so does $T\times X$ by \cref{lem:product-Cartan-datum}.
By \cref{thm:rigidity-cartan-criterion}, we have that \cref{mainthm} holds for $T \times X$, and so by \cref{lem:covering}, we have proven the Theorem for $N$.
\end{proof}
\printbibliography
\end{document}